\documentclass[11pt,a4paper]{article}
\usepackage[T1]{fontenc}
\usepackage[utf8]{inputenc}
\usepackage{lmodern,amsmath,amssymb,amsthm,mathtools}
\usepackage[margin=28mm]{geometry}
\usepackage{microtype,enumitem,booktabs,longtable,array}
\usepackage[dvipsnames]{xcolor}
\usepackage{tikz,caption}
\usetikzlibrary{arrows.meta,decorations.markings}
\usepackage[colorlinks=true,linkcolor=MidnightBlue,citecolor=MidnightBlue,urlcolor=MidnightBlue]{hyperref}
\usepackage{bookmark}
\numberwithin{equation}{section}
\newtheorem{theorem}{Theorem}[section]
\newtheorem{mainresult}{Main result}
\newtheorem{proposition}[theorem]{Proposition}
\newtheorem{lemma}[theorem]{Lemma}
\newtheorem{corollary}[theorem]{Corollary}
\theoremstyle{definition}
\newtheorem{definition}[theorem]{Definition}
\newtheorem{remark}[theorem]{Remark}
\newtheorem{example}[theorem]{Example}
\newcommand{\R}{\mathbb R}
\newcommand{\N}{\mathbb N}
\newcommand{\Z}{\mathbb Z}
\newcommand{\A}{\mathcal A}
\newcommand{\B}{\mathcal B}
\newcommand{\M}{\mathcal M}
\newcommand{\osc}{\operatorname{osc}}
\newcommand{\db}{d_{\mathrm{comb}}}

\setlist[enumerate]{itemsep=3pt,topsep=5pt}
\allowdisplaybreaks[2]
\hypersetup{pdftitle={Stationary Hamilton--Jacobi Equations on Infinite Locally Finite Networks},pdfauthor={Zhiheng Wang}}
\title{Stationary Hamilton--Jacobi Equations on Infinite Locally Finite Networks}
\author{Zhiheng Wang\\[0.3em]\small Nanjing University}
\date{}
\begin{document}
\maketitle
\begin{abstract}
We study stationary Hamilton--Jacobi equations on infinite, connected, locally finite metric networks with the vertex condition of Siconolfi and Sorrentino. Restriction to the vertices identifies global viscosity solutions with solutions of a discrete functional equation, and we prove that global solutions exist precisely at the levels $a\ge c$, where $c$ is a finite critical value. A vertex $x$ belongs to the Aubry set if the critical action potential satisfies $S_c(x,x)=0$. On an infinite network, this infimum need not be attained by a closed walk. When the Aubry vertex set is nonempty, admissible data on it admit a maximal critical extension. A critical solution coincides with this extension if every vertex is the endpoint of a backward path calibrated by that solution and meeting the Aubry set. An example exhibits two distinct critical solutions with the same Aubry data when this recurrence condition fails for one of them. For every $a\ge c$, we represent each global viscosity solution on the whole network as a pointwise minimum of additive translates of Busemann functions obtained from its backward calibrated paths. At $a=c$, the Busemann classes in this formula belong to the compact set of extended static classes.
\end{abstract}
\tableofcontents
\newpage

\section{Introduction}\label{sec:introduction}
\subsection{Background and motivation}

In weak KAM theory, the action potential bounds the increments of a subsolution between two points. Calibrated paths realize this bound, and at the critical level the Aubry set records action equalities shared by all critical subsolutions. Fathi and Siconolfi developed this approach for quasiconvex Hamiltonians \cite{FathiSiconolfi}, and Zavidovique studied its discrete counterpart \cite{Zavidovique}.

On a network, one-dimensional equations on the open arcs must be coupled at vertices where the incident Hamiltonians may differ. Schieborn and Camilli \cite{SchiebornCamilli} used a distance associated with the Hamiltonian to represent solutions of a network Dirichlet problem. Our starting point is the finite-network theory of Siconolfi and Sorrentino \cite{SS18}. At each vertex they impose a one-sided state constraint, related to those of optimal control \cite{Soner}, on at least one incoming arc. In discrete terms, the increment across each edge is bounded by its directed action, with equality on some incoming edge at every vertex. The resulting equation on vertex values determines the solution on the arcs.

We ask how existence and uniqueness change on an infinite locally finite network. Following edges of equality backward on a finite graph eventually gives a repeated vertex and hence a closed walk of zero action. At the critical level the solution can therefore be recovered along the path from its value at an Aubry vertex. On an infinite graph a backward calibrated path may escape every finite set. The Aubry set may be empty, and even a nonempty Aubry set may fail to determine a solution.

Our representation formula draws on Contreras's work on noncompact manifolds \cite{Contreras}. Along a backward calibrated path, normalized action potentials converge to a Busemann function. Taking a pointwise minimum of translates of these functions and extending from vertices to arcs recovers every global network solution at every level $a\ge c$ (Main result~\ref{main:representation}).

\subsection{Main results}

Let $\Gamma$ be a connected infinite locally finite metric network with vertex set $V$, under the assumptions of Sections~\ref{sec:graphs} and~\ref{sec:assumptions}. On each oriented arc $\gamma$ we consider $H_\gamma(s,(U\circ\gamma)'(s))=a$ in the viscosity sense, with the vertex condition described above. Write $\sigma_a(e)$ for the directed action of an edge $e$, and $o(e),t(e)$ for its initial and terminal vertices. We impose no boundary condition at infinity.

\begin{mainresult}\label{main:existence}
Global network viscosity solutions exist precisely at the levels $a\ge c$ for a finite critical value $c$. At every such level, restriction to $V$ gives a bijection between network solutions and solutions of the discrete functional equation.
\end{mainresult}
The discrete equation expresses the vertex condition in terms of the directed actions,
\[
u(x)=(T_a u)(x):=\min_{t(e)=x}\{u(o(e))+ \sigma_a(e)\},\qquad x\in V.
\]
We denote the unique network extension of a discrete solution $u$ by $\mathcal L_a u$. The correspondence is proved in Theorem~\ref{thm:trace}. For existence, the action potentials based at vertices tending to infinity are normalized at a fixed vertex. Local finiteness allows a pointwise subsequential limit to pass through the minimum in the discrete equation (Theorem~\ref{thm:existence}).

Write $S_a(z,x)$ for the infimum of the actions of paths from $z$ to $x$ traversing at least one edge. In particular, $S_c(x,x)$ measures the least return action in the sense of an infimum. Define the Aubry vertex set by $\A_c^V=\{x\in V:S_c(x,x)=0\}$. The infimum can vanish even when every closed walk based at $x$ has positive action (Example~\ref{ex:ladder}).

\begin{mainresult}\label{main:data}
Suppose $\A_c^V\ne\varnothing$ and $g:\A_c^V\to\R$ satisfies $g(y)-g(z)\le S_c(z,y)$ for all $z,y\in\A_c^V$. Then
\[
u_g(x)=\inf_{z\in\A_c^V}\{g(z)+S_c(z,x)\},\qquad x\in V,
\]
extends to a critical network solution $U_g=\mathcal L_c u_g$ that is greatest among all critical network subsolutions with these data. A critical solution $U$ with the same data equals $U_g$ if every vertex is the endpoint of a backward path calibrated by $U|_V$ that meets $\A_c^V$.
\end{mainresult}
Example~\ref{ex:Aubrydata} exhibits two critical solutions with the same data on a nonempty Aubry set. Only one satisfies the recurrence assumption in Main result~\ref{main:data}.

To account for paths escaping to infinity, we use Busemann functions. Set $\Phi_a(z,x)=S_a(z,x)$ for $z\ne x$ and $\Phi_a(x,x)=0$. At any level $a\ge c$, a backward calibrated path ending at $q$ yields a Busemann function by taking the limit of $\Phi_a(z,\cdot)-\Phi_a(z,q)$ as $z$ runs backward along the path. For a discrete solution $u$, let $\B_a^-(u)$ be the set of Busemann classes modulo additive constants obtained from its backward calibrated paths.

\begin{mainresult}\label{main:representation}
Let $U$ be a global network viscosity solution at level $a\ge c$ and $u=U|_V$. For each $\alpha\in\B_a^-(u)$, choose a backward $u$-calibrated path representing $\alpha$, denote its terminal vertex by $q_\alpha$, and let $b_{\alpha,q_\alpha}$ be the representative vanishing there. Then
\[
U(\xi)=\min_{\alpha\in\B_a^-(u)}
\bigl\{u(q_\alpha)+(\mathcal L_a b_{\alpha,q_\alpha})(\xi)\bigr\},
\qquad \xi\in\Gamma.
\]
Each term is independent of the choice of path representing its class. At $a=c$, every class in this representation belongs to the extended static set $\A_c^-$ of Definition~\ref{def:extended}.
\end{mainresult}

\subsection{Outline of the paper}\label{sec:outline}

Section~\ref{sec:graphs} introduces the network, its intrinsic metric, and the associated oriented graph. Section~\ref{sec:assumptions} gives the Hamiltonian assumptions and defines network viscosity solutions and the critical value. Section~\ref{sec:local} collects the one-dimensional results used to solve the equation on each arc and to compute the directed edge actions.

Section~\ref{sec:DFE} develops the theory on the vertex set. Theorems~\ref{thm:trace} and~\ref{thm:existence} establish Main result~\ref{main:existence}. Theorem~\ref{thm:Aubrydata} and Proposition~\ref{prop:recurrenceuniqueness} give the vertex form of Main result~\ref{main:data}. After characterizing the extended static classes in Theorem~\ref{thm:extended}, we construct Busemann functions in Proposition~\ref{thm:Busemann} and prove the vertex representation in Theorem~\ref{thm:criticalrepresentation}. Corollary~\ref{cor:AubryBusemannuniqueness} uses this representation to characterize when Aubry data determine every critical solution.

Section~\ref{sec:lifting} returns to the network. It establishes calibration up to any point of an arc and rigidity on Aubry edges. Proposition~\ref{thm:networkAubrydata} and Theorem~\ref{thm:criticalnetworkrepresentation} complete Main results~\ref{main:data} and~\ref{main:representation} on all of $\Gamma$.

Section~\ref{sec:examples} gives a range of examples illustrating phenomena that can occur on infinite networks.

\section{Networks and graph-theoretic preliminaries}\label{sec:graphs}
\subsection{The network and its oriented arcs}\label{sec:networkgeometry}

We first describe the arcs of the network as parametrized curves in
$\R^N$, following \cite[Section~3A]{SS18}. Their Euclidean arclengths
and their incidence at the endpoints determine an intrinsic path
distance on their union. Throughout the paper we equip the network
with the topology induced by this distance.

\begin{definition}\label{def:metricnetwork}
Let $\mathcal E$ be a family of oriented arcs in $\R^N$. Each arc is
given with a fixed $C^1$ parametrization $\gamma:[0,1]\to\R^N$
satisfying $|\dot\gamma(s)|>0$ on $[0,1]$. Write
\[
r_\gamma(s)=\int_0^s|\dot\gamma(\tau)|\,d\tau,\qquad
\ell_\gamma=r_\gamma(1).
\]
Thus $r_\gamma(s)$ is the arclength traversed from $\gamma(0)$ up
to parameter $s$, and $\ell_\gamma$ is the total length.
Each arc is injective except that its two endpoints may coincide, in
which case we call it a closed arc. With every $\gamma$, the family
contains its distinct reverse $\widetilde\gamma$. The reversal and the
network $\Gamma\subset\R^N$ are given by
\begin{equation}\label{eq:arcreversal}
\widetilde\gamma(s)=\gamma(1-s),\qquad
\Gamma=\bigcup_{\gamma\in\mathcal E}\gamma([0,1]).
\end{equation}
The pair $\gamma,\widetilde\gamma$ represents one geometric arc.
Distinct geometric arcs can meet only at their endpoints:
\begin{equation}\label{eq:arcintersection}
\gamma((0,1))\cap\eta([0,1])=\varnothing
\qquad\text{if }\eta\notin\{\gamma,\widetilde\gamma\}.
\end{equation}
The vertex set and the family of oriented closed arcs are
\[
V=\{\gamma(0),\gamma(1):\gamma\in\mathcal E\},
\qquad
\mathcal E^*=\{\gamma\in\mathcal E:\gamma(0)=\gamma(1)\}.
\]

A route in $\Gamma$ is a finite concatenation of portions of arcs
with matching endpoints. Traversing $\gamma$ from parameter $s$ to
parameter $t$ contributes $|r_\gamma(t)-r_\gamma(s)|$ to the length of the
route. For $x,y\in\Gamma$, let $d_\Gamma(x,y)$ be the infimum of the
lengths of all such routes from $x$ to $y$, with $d_\Gamma(x,x)=0$.
We call $d_\Gamma$ the intrinsic path distance. The network consists
of $\Gamma$ together with its specified arc decomposition and this
distance.
\end{definition}

We impose the following standing geometric assumptions:
\begin{enumerate}[label=\textup{(N\arabic*)},leftmargin=19mm]
\item $V$ is infinite, and any two vertices can be joined by a finite
concatenation of arcs.
\item For each $x\in V$, the outgoing arc star
\[
\mathcal E_x=\{\gamma\in\mathcal E:\gamma(0)=x\}
\]
is finite.
\item The arc lengths have a common positive lower bound:
\begin{equation}\label{eq:lengths}
\ell_*:=\inf_{\gamma\in\mathcal E}\ell_\gamma>0.
\end{equation}
\end{enumerate}
By reversal, the family of incoming arcs at each vertex is also finite.
A closed arc based at $x$ contributes both of its orientations to
$\mathcal E_x$, one for each direction in which it can be traversed
from $x$. Distinct geometric arcs may have the same pair of endpoints.
By \eqref{eq:arcintersection}, each point of $\Gamma\setminus V$
belongs to the interior of a unique geometric arc. Vertex valences
and arc lengths may be unbounded above.

\paragraph{Topology of the network.}
By local finiteness, the topology induced by $d_\Gamma$ coincides
with the quotient topology obtained by taking one interval for each
geometric arc and identifying endpoints that represent the same vertex.
Small intrinsic balls are intervals at interior points and unions of
initial arc segments, one in each incident direction, at vertices.
Since $|x-y|\le d_\Gamma(x,y)$, the Euclidean subspace topology on
$\Gamma$ is coarser and may be strictly coarser for an infinite network.

\subsection{The associated graph and the arc--edge correspondence}\label{sec:graphcorrespondence}
\begin{definition}\label{def:associatedgraph}
Let $E$ be an abstract set disjoint from $V$, with a bijection $\Psi:E\to\mathcal E$. Write $\gamma_e=\Psi(e)$ and define
\begin{equation}\label{eq:arcgraph}
o(e)=\gamma_e(0),\qquad t(e)=\gamma_e(1),\qquad
\bar e=\Psi^{-1}(\widetilde{\gamma_e}).
\end{equation}
The associated graph is $X=(V,E)$ with these incidence maps and this reversal. Its outgoing star at $x$ is $E_x=\{e\in E:o(e)=x\}$.
\end{definition}

The graph has the same vertices as the network, but its edges record the arcs without their interior points. The correspondence gives
\[
o(\bar e)=t(e),\qquad t(\bar e)=o(e),\qquad
\overline{\bar e}=e\ne\bar e,\qquad
\gamma_{\bar e}(s)=\gamma_e(1-s).
\]
Thus $e$ and $\bar e$ are distinct orientations of the same geometric
arc, even for a loop. The map $\Psi$ takes $E_x$ bijectively onto
$\mathcal E_x$ and takes loops bijectively onto $\mathcal E^*$.
Distinct geometric arcs joining the same two vertices give parallel
edges. We set $\ell_e=\ell_{\gamma_e}$, so that
$\ell_{\bar e}=\ell_e$ and $\inf_{e\in E}\ell_e=\ell_*>0$.

By \textup{(N1)}, the underlying undirected graph is connected.
Since each arc has a reverse, any two distinct vertices are joined
by a directed path in either direction. By \textup{(N2)}, the graph
is locally finite:
\[
\#E_x=\#\mathcal E_x<\infty,\qquad
\{e:t(e)=x\}=\{\bar e:e\in E_x\}.
\]

\subsection{Paths, balls, and metric consequences}
\begin{definition}\label{def:paths}
A finite path is a sequence $P=(e_1,\ldots,e_N)$ with $N\ge1$ and $t(e_j)=o(e_{j+1})$. Its length $|P|$ is the number $N$ of edges, counted with multiplicity. A closed walk is such a path with the same initial and terminal vertex. A simple path has no repeated vertices; a simple directed cycle has no repeated vertices except its identical endpoints. A loop is a simple cycle of length one, and $e\bar e$ is a simple directed cycle of length two when $o(e)\ne t(e)$.
\end{definition}
Under $\Psi$, a path $P=(e_1,\ldots,e_N)$ corresponds to the continuous concatenation
\[
\gamma_P(t)=\gamma_{e_j}(t-j+1)\qquad(j-1\le t\le j,\ 1\le j\le N).
\]
At time $j$, the endpoint of $\gamma_{e_j}$ and the initial point
of $\gamma_{e_{j+1}}$ coincide because $t(e_j)=o(e_{j+1})$.
The route $\gamma_P$ joins $o(e_1)$ to $t(e_N)$ and has metric length
$\sum_{j=1}^N\ell_{e_j}$. Each traversal contributes its full arc
length, including repeated traversals of the same arc.

Set $\db(x,x)=0$, and for $x\ne y$ let $\db(x,y)$ be the least number of edges in a path from $x$ to $y$. Fix a base vertex $o$ and write
\[
B_R(o)=\{x\in V:\db(o,x)\le R\}\qquad(R\in\N\cup\{0\}).
\]

\begin{lemma}\label{lem:finiteballs}
Every combinatorial ball $B_R(o)$ is finite, and $V$ and $E$ are countable. A sequence $(z_n)$ leaves every finite subset of $V$ if and only if $\db(o,z_n)\to\infty$.
\end{lemma}
\begin{proof}
Starting from $B_0(o)=\{o\}$, the identity
\[
B_{R+1}(o)=B_R(o)\cup\bigcup_{x\in B_R(o)}\{t(e):o(e)=x\}
\]
and local finiteness prove finiteness of the balls by induction. Connectedness gives $V=\bigcup_{R\ge0}B_R(o)$, so $V$ is countable; finite incidence then gives countability of $E$. Finally, every finite vertex set is contained in some ball. Applying this observation in one direction, and using the finiteness of each ball in the other, proves the escape criterion.
\end{proof}

\begin{proposition}\label{prop:metricgeometry}
For distinct vertices $x,y\in V$,
\begin{equation}\label{eq:vertexmetric}
d_\Gamma(x,y)
=\inf_{P=(e_1,\ldots,e_m):\,x\to y}\sum_{j=1}^m\ell_{e_j}
\ge \ell_*\,\db(x,y).
\end{equation}
Every closed ball in $(\Gamma,d_\Gamma)$ is compact, and every compact
subset of $\Gamma$ meets only finitely many geometric arcs.
For a fixed vertex $o$ and a sequence $(z_n)$ in $V$,
\[
d_\Gamma(o,z_n)\longrightarrow\infty
\quad\Longleftrightarrow\quad
(z_n)\text{ eventually leaves every finite subset of }V.
\]
\end{proposition}
\begin{proof}
Each edge path $P=(e_1,\ldots,e_m)$ from $x$ to $y$ gives a route
of length $\sum_{j=1}^m\ell_{e_j}$. Conversely, consider any finite
route from $x$ to $y$ and split it at its visits to vertices.
A portion returning to the same vertex can be deleted. A portion
between distinct successive vertices lies on a single geometric arc
and has length at least the length of that arc. Traversing these arcs
in order gives an edge path no longer than the original route.
Taking infima gives the equality in \eqref{eq:vertexmetric}.
Every such path has at least $\db(x,y)$ edges, each of length at least
$\ell_*$, which gives the inequality.

Fix $o\in V$ and $R\ge 0$, and let
$K_R=\{p\in\Gamma:d_\Gamma(o,p)\le R\}$.
By \eqref{eq:vertexmetric}, $K_R\cap V$ is contained in the
combinatorial ball $B_{\lfloor R/\ell_*\rfloor}(o)$, which is finite
by Lemma~\ref{lem:finiteballs}.
Let $\gamma$ be a geometric arc with endpoints $v,w$, and suppose
$p\in\gamma([0,1])\cap K_R$. Every route from $o$ to $p$ passes
through $v$ or $w$, since $o$ is a vertex and distinct geometric
arcs meet only at endpoints. Taking the infimum over these routes gives
\[
\min\{d_\Gamma(o,v),d_\Gamma(o,w)\}\le d_\Gamma(o,p)\le R.
\]
Thus every arc meeting $K_R$ has an endpoint in the finite set
$K_R\cap V$. By \textup{(N2)}, each vertex in this set is incident
to finitely many arcs, so only finitely many arcs meet $K_R$.

For any arc $\gamma$, the subarc from $\gamma(s)$ to $\gamma(t)$ gives
\[
d_\Gamma(\gamma(s),\gamma(t))\le |r_\gamma(t)-r_\gamma(s)|.
\]
Since $r_\gamma$ is continuous, so is $\gamma$ as a map into
$(\Gamma,d_\Gamma)$. Its image is therefore compact.
Thus $K_R$ is a closed subset of a finite union of compact arcs and
is compact. A closed ball with any center is a closed subset of some
$K_R$, and every compact set is contained in some $K_R$.

Finally, if $(z_n)$ eventually leaves every finite vertex set, it
eventually leaves $K_R\cap V$ for each $R$, so $d_\Gamma(o,z_n)\to\infty$.
Conversely, every finite vertex set is contained in some $K_R$,
so $d_\Gamma(o,z_n)\to\infty$ implies the stated escape property.
\end{proof}
The lower length bound is an additional infinite-network assumption: without it, a combinatorially escaping path can have finite total length. All examples below have unit lengths.

\subsection{Functions and edge coordinates}\label{sec:networkfunctions}
For $U:\Gamma\to\R$, write $u=U|_V$ and $w_e=U\circ\gamma_e$.
By the quotient description of the topology, a family of continuous
functions $w_e:[0,1]\to\R$ defines a continuous function on $\Gamma$
exactly when, for some $u:V\to\R$,
\[
w_{\bar e}(s)=w_e(1-s),\qquad
w_e(0)=u(o(e)),\qquad w_e(1)=u(t(e)).
\]
For a loop the two endpoint values coincide.

We write $C^1(\Gamma\setminus V)$ for the continuous functions on
$\Gamma$ whose restrictions to the open arcs are $C^1$ in the arc
coordinate. For such a function $U$ and an interior point $x=\gamma(s)$,
the tangent line $T_x\Gamma$ is spanned by $\dot\gamma(s)$.
The differential $D_\Gamma U(x)$ is the linear functional on this line
determined by
\[
D_\Gamma U(x)[\dot\gamma(s)]=(U\circ\gamma)'(s).
\]
In the direction of increasing $s$, the derivative with respect to
arclength is $(U\circ\gamma)'(s)/|\dot\gamma(s)|$.

\section{The Hamilton--Jacobi setting}\label{sec:assumptions}
\subsection{Hamiltonian assumptions}
\begin{definition}\label{def:networkHamiltonian}
A Hamiltonian on $\Gamma$ is a family $H=\{H_\gamma\}_{\gamma\in\mathcal E}$,
where $H_\gamma:[0,1]\times\R\to\R$ is given in the fixed parameter
$s$ of the oriented arc $\gamma$. For a differentiable function $U$
on the open arc, its momentum in this coordinate is
$p=(U\circ\gamma)'(s)$. Opposite orientations satisfy
\begin{equation}\label{eq:orientation}
H_{\widetilde\gamma}(s,p)=H_\gamma(1-s,-p).
\end{equation}
Its representative on the associated graph is $H_e=H_{\Psi(e)}$. In particular,
\[
H_{\bar e}(s,p)=H_e(1-s,-p).
\]
\end{definition}
At a common vertex, each incident arc carries its own endpoint
Hamiltonian. We impose the following assumptions in the chosen arc
coordinates of the oriented arcs $\gamma\in\mathcal E$ (see \cite[Section~3B]{SS18}).
\begin{enumerate}[label=\textup{(HJ\arabic*)},ref=HJ\arabic*,leftmargin=19mm,series=hjassumptions]
\item $H_\gamma$ is continuous in $(s,p)$ for every $\gamma\in\mathcal E$.
\item The family is uniformly coercive in $p$:
\begin{equation}\label{eq:uniformcoercive}
\lim_{R\to\infty}\inf_{\gamma\in\mathcal E,\ s\in[0,1],\ |p|\ge R}H_\gamma(s,p)=+\infty.
\end{equation}
\item For every $\gamma\in\mathcal E$, $s\in[0,1]$, and $a\in\R$, the sublevel set $\{p:H_\gamma(s,p)\le a\}$ is convex and satisfies
\begin{equation}\label{eq:strictsublevel}
\operatorname{Int}\{p:H_\gamma(s,p)\le a\}=\{p:H_\gamma(s,p)<a\}.
\end{equation}
\item\label{ass:zero-momentum} The Hamiltonians have a common upper bound at zero momentum:
\begin{equation}\label{eq:M0}
M_0:=\sup_{\gamma\in\mathcal E}\max_{s\in[0,1]}H_\gamma(s,0)<+\infty.
\end{equation}
\end{enumerate}
For each fixed level $a$, \textup{(HJ2)} bounds the momenta in
$\{p:H_\gamma(s,p)\le a\}$ uniformly in $\gamma$ and $s$.
The bound in \textup{(\ref{ass:zero-momentum})} provides a common feasible level in
Section~\ref{sec:energylevels}.

\subsection{The network equation and viscosity solutions}

We use the notions in \cite[Definitions~3.4--3.6]{SS18}, with the same local conditions on every arc of the infinite network. For an oriented arc $\gamma\in\mathcal E$, the equation is
\begin{equation}\label{eq:HJ}
H_\gamma(s,w'(s))=a\qquad\text{in }(0,1).
\end{equation}
For a network function $U$, we take $w=U\circ\gamma$.
The notation $H(x,D_\Gamma U)=a$ refers on each open arc to
\eqref{eq:HJ} in its fixed coordinate $s$. The condition at a
vertex is given separately below.

On $(0,1)$ we use the usual notions of viscosity subsolution and solution
of \eqref{eq:HJ}.

\begin{definition}[Constrained subtangents and state constraints]\label{def:stateconstraint}
Let $w\in C([0,1])$ and $s_0\in\{0,1\}$. A function
$\varphi\in C^1([0,1])$ is a \emph{constrained subtangent} to $w$ at $s_0$
if $\varphi(s_0)=w(s_0)$ and there exists $\delta>0$ such that
\[
\varphi(s)\le w(s)
\qquad\text{for all }s\in[0,1]\cap(s_0-\delta,s_0+\delta).
\]
We say that $w$ satisfies the \emph{state-constraint boundary condition}
for \eqref{eq:HJ} at $s_0$ if every constrained subtangent $\varphi$ to $w$
at $s_0$ satisfies
\[
H_\gamma(s_0,\varphi'(s_0))\ge a.
\]
Here $\varphi'(s_0)$ denotes the right derivative at $0$ and the left
derivative at $1$.
\end{definition}

\begin{definition}[Network subsolutions and solutions]\label{def:network}
Let $U:\Gamma\to\R$. We call $U$ a \emph{network $a$-subsolution} if
\begin{enumerate}[label=\textup{(\roman*)},leftmargin=8mm]
\item $U$ is continuous on $\Gamma$.
\item For every $\gamma\in\mathcal E$, the function $U\circ\gamma$ is a
viscosity subsolution of \eqref{eq:HJ} on $(0,1)$.
\end{enumerate}

We call $U$ a \emph{network viscosity $a$-solution}, or simply a
\emph{network $a$-solution}, if
\begin{enumerate}[label=\textup{(\roman*)},leftmargin=8mm]
\item $U$ is continuous on $\Gamma$.
\item For every $\gamma\in\mathcal E$, the function $U\circ\gamma$ is a
viscosity solution of \eqref{eq:HJ} on $(0,1)$.
\item For every vertex $x\in V$, there exists an arc $\gamma$ with
$\gamma(1)=x$ such that $U\circ\gamma$ satisfies the state-constraint
boundary condition at $s=1$.
\end{enumerate}
In edge notation, condition \textup{(iii)} holds if and only if, for every
$x\in V$, one can choose an incoming edge $e$ with $t(e)=x$ such that
\begin{equation}\label{eq:stateconstraint}
H_e(1,\varphi'(1))\ge a
\end{equation}
for every constrained subtangent $\varphi$ to $U\circ\gamma_e$ at $1$.
\end{definition}
As in \cite[Definition~3.6]{SS18}, network subsolutions carry no additional vertex inequality, and no separate notion of network supersolution is needed. The tests in \eqref{eq:stateconstraint} concern the restriction to the selected arc only. For a closed arc, the identity $U(\gamma(0))=U(\gamma(1))$ follows from $U$ being a function on the network; the two endpoint tests remain one-sided in the arc coordinate. Reversing an arc preserves the interior viscosity conditions and interchanges the state-constraint conditions at $0$ and $1$, by \eqref{eq:orientation}.

No boundedness or boundary condition at infinity is imposed on $U$.

\subsection{Local thresholds and the critical value}\label{sec:energylevels}

\begin{definition}\label{def:thresholds}
For each arc $\gamma\in\mathcal E$, define its local threshold by
\begin{equation}\label{eq:thresholds}
a_\gamma=\max_{s\in[0,1]}\min_{p\in\R}H_\gamma(s,p).
\end{equation}
For a closed arc $\gamma\in\mathcal E^*$, let $c_\gamma^{\mathrm{per}}$ be
the infimum of all levels $a$ for which there exists $w\in C([0,1])$
such that $w(0)=w(1)$ and $w$ is a viscosity subsolution of
$H_\gamma(s,w'(s))=a$ in $(0,1)$. Periodicity here refers only to the
endpoint values of $w$.

The common threshold of the network is
\begin{equation}\label{eq:a0}
a_0=\sup\bigl(\{a_\gamma:\gamma\in\mathcal E\setminus\mathcal E^*\}
\cup\{c_\gamma^{\mathrm{per}}:\gamma\in\mathcal E^*\}\bigr),
\end{equation}
as in \cite[equation~(7)]{SS18}, with a supremum over the arcs of the
infinite network.
\end{definition}

We impose one further assumption on the Hamiltonians.
\begin{enumerate}[resume*=hjassumptions]
\item\label{ass:threshold} For every arc $\gamma\in\mathcal E$ with $a_\gamma=a_0$,
\[
\min_{p\in\R}H_\gamma(s,p)=a_\gamma\qquad(s\in[0,1]).
\]
\end{enumerate}

On a closed arc $\gamma$, the constant function $w\equiv0$ has equal
endpoint values and is a subsolution at level $\max_{s\in[0,1]}H_\gamma(s,0)$.
Any viscosity subsolution at level $a$ on an arc is Lipschitz by coercivity
and satisfies $H_\gamma(s,w'(s))\le a$ almost everywhere.
Thus $\min_p H_\gamma(s,p)\le a$ on $[0,1]$ by continuity, and $a_\gamma\le a$.
In particular, the set defining $c_\gamma^{\mathrm{per}}$ is nonempty and
\[
a_\gamma\le c_\gamma^{\mathrm{per}}\le\max_{s\in[0,1]}H_\gamma(s,0)\le M_0
\qquad(\gamma\in\mathcal E^*).
\]
Proposition~\ref{prop:weights} shows that the infimum is attained.
The supremum in \eqref{eq:a0} need not be attained on an infinite network.

Since $a_\gamma\le a_0$ for every arc, a level $a\ge a_0$ can equal
$a_\gamma$ only when $a=a_\gamma=a_0$.

\begin{remark}
Condition \eqref{eq:strictsublevel} is stronger than quasiconvexity alone. In particular, a minimizing interval of positive length is excluded: its interior would be nonempty while the strict sublevel at the minimum is empty. Under \textup{(\ref{ass:threshold})}, the two level roots coincide everywhere on an arc with $a=a_\gamma=a_0$. This is the threshold-level uniqueness mechanism identified in \cite[Remark~3.3]{SS18}. Although several discrete arguments use weaker assumptions, \textup{(\ref{ass:threshold})} remains a standing hypothesis throughout this paper.
\end{remark}

\begin{definition}[Critical value]\label{def:critical}
The critical value is
\begin{equation}\label{eq:criticaldefinition}
c=\inf\{a\in\R:\text{a network }a\text{-subsolution exists}\}.
\end{equation}
\end{definition}
A network $a$-subsolution restricts to a subsolution on each arc, with equal
endpoint values on every closed arc. Hence $a\ge a_0$. By \textup{(\ref{ass:zero-momentum})},
the constant function $U\equiv0$ is a network $M_0$-subsolution. It follows that
\begin{equation}\label{eq:criticalbounds}
a_0\le c\le M_0<+\infty.
\end{equation}
Section~\ref{sec:DFE} proves attainment at $c$ and identifies all feasible and solvable levels.

On the associated graph we write $a_e=a_{\gamma_e}$ for every edge
$e\in E$ and $c_e^{\mathrm{per}}=c_{\gamma_e}^{\mathrm{per}}$ for every loop,
where $\gamma_e=\Psi(e)$.

\section{Local one-dimensional results}\label{sec:local}
Fix an edge $e\in E$ with oriented arc $\gamma_e=\Psi(e)$ and let $a\ge a_e$. Define
\begin{equation}\label{eq:branches}
p_{e,a}^-(s)=\min\{p:H_e(s,p)=a\},\qquad
p_{e,a}^+(s)=\max\{p:H_e(s,p)=a\}.
\end{equation}
For each $s\in[0,1]$, continuity, coercivity and quasiconvexity give
$\{p:H_e(s,p)\le a\}=[p_{e,a}^-(s),p_{e,a}^+(s)]$.

\begin{proposition}\label{prop:local}
At $a=a_e$, the assertions about equality of the roots, uniqueness and the
terminal state constraint assume that $\min_{p\in\R}H_e(s,p)=a_e$ for all $s\in[0,1]$.
The roots in \eqref{eq:branches} are continuous in $(s,a)$, with
\[
\begin{aligned}
a>a_e&\ \Longrightarrow\ p_{e,a}^-(s)<p_{e,a}^+(s)&& (s\in[0,1]),\\
a=a_e&\ \Longrightarrow\ p_{e,a}^-(s)=p_{e,a}^+(s)&& (s\in[0,1]).
\end{aligned}
\]
\begin{enumerate}[label=\textup{(\roman*)}]
\item A function $w\in C([0,1])$ that is a viscosity subsolution on $(0,1)$ is Lipschitz and satisfies $p_{e,a}^-\le w'\le p_{e,a}^+$ a.e. Conversely, this derivative condition for a Lipschitz function implies the viscosity subsolution property.
\item Endpoint values $w(0)=\alpha$, $w(1)=\beta$ are admissible for a subsolution exactly when
\begin{equation}\label{eq:admissible}
\int_0^1p_{e,a}^-\,ds\le\beta-\alpha\le\int_0^1p_{e,a}^+\,ds.
\end{equation}
For admissible values the unique interior viscosity solution, continuous up to the endpoints, is
\begin{equation}\label{eq:edgeformula}
w(s)=\min\left\{\alpha+\int_0^s p_{e,a}^+(t)\,dt,
\ \beta-\int_s^1p_{e,a}^-(t)\,dt\right\}.
\end{equation}
It is also the maximal subsolution with those endpoint values.
\item An interior solution continuous up to the endpoints satisfies the terminal state constraint if and only if
\begin{equation}\label{eq:maximalbranch}
w(s)=w(0)+\int_0^s p_{e,a}^+(t)\,dt.
\end{equation}
Equivalently, its endpoint increment equals $\int_0^1p_{e,a}^+$. At $a=a_e$, all subsolutions differ only by a constant.
\end{enumerate}
\end{proposition}

These single-arc results follow as in \cite[Section~5A and Propositions~5.5--5.6]{SS18}.

\begin{definition}[Directed action]\label{def:action}
For a fixed edge $e\in E$ and $a\ge a_e$, its directed action is
\begin{equation}\label{eq:edgeaction}
\sigma_a(e)=\int_0^1p_{e,a}^+(s)\,ds.
\end{equation}
By \eqref{eq:orientation}, $a_{\bar e}=a_e$ and
$p^+_{\bar e,a}(s)=-p^-_{e,a}(1-s)$. Hence
\begin{equation}\label{eq:reverseaction}
\sigma_a(\bar e)=-\int_0^1p_{e,a}^-(s)\,ds,
\qquad \sigma_a(e)+\sigma_a(\bar e)\ge0.
\end{equation}
\end{definition}

\begin{proposition}\label{prop:weights}
For each fixed edge $e$, $a\mapsto\sigma_a(e)$ is continuous and strictly
increasing on $[a_e,\infty)$. If $e$ is a loop, equal endpoint values
are admissible at level $a\ge a_e$ if and only if both directed actions
are nonnegative. The threshold $c_e^{\mathrm{per}}$ is attained.
If $c_e^{\mathrm{per}}>a_e$, at least one directed action vanishes at
$c_e^{\mathrm{per}}$. If $c_e^{\mathrm{per}}=a_e=a_0$, both vanish there.
\end{proposition}
\begin{proof}
For $b>a\ge a_e$, the point $p^+_{e,a}(s)$ lies in the interior of the
$b$-sublevel, so $p^+_{e,a}(s)<p^+_{e,b}(s)$. Integration gives strict
increase, and continuity follows from joint continuity of the upper root
on compact level intervals, as in \cite[Lemma~5.15]{SS18}.

For a loop, \eqref{eq:admissible} with $\alpha=\beta$ becomes
$\sigma_a(e)\ge0$ and $\sigma_a(\bar e)\ge0$ by \eqref{eq:reverseaction}.
The levels satisfying these inequalities form a closed subset of
$[a_e,\infty)$ containing $M_0$, since the constant function is a
subsolution at $M_0$. Its least element is therefore $c_e^{\mathrm{per}}$.
If $c_e^{\mathrm{per}}>a_e$ and both directed actions were positive there,
continuity would make a smaller level in $[a_e,c_e^{\mathrm{per}})$ admissible.
If $c_e^{\mathrm{per}}=a_e=a_0$, the roots coincide everywhere by
\textup{(\ref{ass:threshold})}, so the two directed actions are opposites. Since both are nonnegative, both are zero.
\end{proof}

For the rest of the paper we take $a\ge a_0$, so that the directed actions
are defined on every edge at the same level.

At level $M_0$, zero belongs to every momentum sublevel. In particular $p^-_{e,M_0}\le0\le p^+_{e,M_0}$, so all directed actions are nonnegative. This is how the Hamiltonian bound furnishes a common feasible energy for the discrete problem.

\section{The discrete functional equation}\label{sec:DFE}
The purpose of this section is to establish existence, uniqueness with prescribed data, and representation of network viscosity solutions through the DFE. We first prove the equivalence of the two equations, determine the feasible levels, and construct global solutions. Calibrated paths and the Aubry set then give a uniqueness criterion. The Peierls barrier, static classes, compactification, and Busemann functions provide further properties and a representation of every solution, including those whose calibrated paths escape to infinity.

\subsection{Equivalence of Hamilton--Jacobi and DFE solutions}\label{sec:tracecorrespondence}
\begin{definition}[Bellman operator and DFE solutions]\label{def:DFE}
For $a\ge a_0$ and $u:V\to\R$, the Bellman operator is
\begin{equation}\label{eq:Bellman}
T_a u(x)=\min_{t(e)=x}\{u(o(e))+\sigma_a(e)\}.
\end{equation}
A discrete $a$-subsolution satisfies $u\le T_a u$, equivalently
\begin{equation}\label{eq:edgeineq}
u(t(e))-u(o(e))\le\sigma_a(e)\qquad(e\in E).
\end{equation}
A DFE solution, also called a discrete $a$-solution, satisfies $u=T_a u$ on all of $V$.
\end{definition}
Local finiteness and connectedness make the Bellman operator a finite minimum over a nonempty set. We retain the term DFE solution for functions on $V$ and viscosity solution for their network extensions.

\begin{theorem}\label{thm:trace}
Fix $a\ge a_0$ and let $u:V\to\R$.
\begin{enumerate}[label=\textup{(\roman*)},leftmargin=8mm]
\item $u$ is a discrete $a$-subsolution if and only if it extends to a network $a$-subsolution. Such extensions need not be unique. Exactly one of them is a viscosity solution of \eqref{eq:HJ} on every open edge.
\item $u$ is a discrete $a$-solution if and only if it extends to a network $a$-solution. In that case the extension is unique.
\end{enumerate}
\end{theorem}
\begin{proof}
Let $U$ be a network subsolution and $u=U|_V$. On an edge $e:x\to y$, the one-dimensional derivative bounds imply
\[
-\sigma_a(\bar e)=\int_0^1p_{e,a}^-\,ds
\le u(y)-u(x)\le\int_0^1p_{e,a}^+\,ds=\sigma_a(e).
\]
Thus $u\le T_au$. Conversely, the discrete inequalities for $e$ and $\bar e$ give exactly this admissible interval. Proposition~\ref{prop:local} supplies the unique interior solution $w_e$ with the prescribed endpoint values.
At the same point of the arc, formula~\eqref{eq:edgeformula} for $\bar e$ at $1-s$ gives the same two terms as for $e$ at $s$, in reverse order. Hence $w_{\bar e}(1-s)=w_e(s)$.
At each vertex $x$, every incident edge solution takes the prescribed value $u(x)$. By Section~\ref{sec:networkfunctions}, the functions $w_e$ thus define a continuous extension $U$ of $u$ to $\Gamma$. Since $U$ solves the equation on every open edge, it is a network subsolution.

It remains to identify the junction condition. Since the incoming minimum is attained,
\[
T_au(y)=u(y)
\quad\Longleftrightarrow\quad
u(y)-u(x)=\sigma_a(e)\quad\text{for some incoming }e:x\to y.
\]
By Proposition~\ref{prop:local}(iii), this equality holds precisely when the extension on that edge satisfies terminal state constraint. This proves both solution implications. Finally, two network solutions with the same trace agree on every edge by the Dirichlet uniqueness in Proposition~\ref{prop:local}(ii).
For $a>a_e$, this uniqueness follows from Ishii's strict subsolution argument~\cite{Ishii}, as in the proof of \cite[Proposition~5.5]{SS18}.
For $a=a_e$, the two slope branches coincide, so one endpoint value determines the solution on $e$.
\end{proof}

Theorem~\ref{thm:trace} establishes a correspondence between network viscosity solutions and DFE solutions. We therefore study the DFE for the rest of this section. In Section~\ref{sec:lifting}, we return to the Hamilton--Jacobi equation by lifting the discrete solutions to the network.

\subsection{Existence of solutions}\label{sec:subsolutionexistence}\label{sec:solutionexistence}
The action potential will determine the levels at which subsolutions exist.
\begin{definition}\label{def:potential}
Fix $a\ge a_0$. For a path $P=(e_1,\ldots,e_N)$, its action is $\sigma_a(P)=\sum_{j=1}^N\sigma_a(e_j)$. The action potential is
\begin{equation}\label{eq:S}
S_a(x,y)=\inf\{\sigma_a(P):P:x\to y,\quad 1\le |P|<\infty\}.
\end{equation}
\end{definition}
There is always a competitor, including on the diagonal, where an incident edge followed by its reverse suffices. Thus $S_a$ takes values in $\R\cup\{-\infty\}$.

\begin{lemma}[Domination]\label{lem:domination}
Fix $a\ge a_0$ and $u:V\to\R$. Then $u$ is a discrete $a$-subsolution if and only if
\[
u(y)-u(x)\le S_a(x,y)\qquad(x,y\in V).
\]
If $S_a$ is finite on $V\times V$, then, for all $x,y,z\in V$ and $e\in E$,
\begin{equation}\label{eq:triangleS}
S_a(x,z)\le S_a(x,y)+S_a(y,z),\qquad
S_a(x,t(e))\le S_a(x,o(e))+\sigma_a(e).
\end{equation}
\end{lemma}
\begin{proof}
Suppose $u\le T_au$. Summing the edge inequalities \eqref{eq:edgeineq} along any path $P=(e_1,\ldots,e_N):x\to y$ gives
\[
u(y)-u(x)=\sum_{j=1}^N\bigl[u(t(e_j))-u(o(e_j))\bigr]\le\sigma_a(P).
\]
Taking the infimum over $P$ yields $u(y)-u(x)\le S_a(x,y)$. In particular, $S_a(x,y)$ is finite since at least one such path exists and has finite action.

Conversely, assume $u(y)-u(x)\le S_a(x,y)$ for all $x,y\in V$. Each edge $e$, including a loop, is itself a path, so
\[
u(t(e))-u(o(e))\le S_a(o(e),t(e))\le\sigma_a(e).
\]
By \eqref{eq:edgeineq}, this gives $u\le T_au$.

Now suppose $S_a$ is finite. Given $\varepsilon>0$, choose paths $P:x\to y$ and $Q:y\to z$ whose actions are within $\varepsilon/2$ of their respective infima. Concatenation gives
\[
S_a(x,z)\le\sigma_a(PQ)=\sigma_a(P)+\sigma_a(Q)<S_a(x,y)+S_a(y,z)+\varepsilon.
\]
Letting $\varepsilon\downarrow0$ proves the first inequality in \eqref{eq:triangleS}.

For the second, append $e$ to any path $P:x\to o(e)$. Then $S_a(x,t(e))\le\sigma_a(P)+\sigma_a(e)$, and taking the infimum over $P$ gives the claim.
\end{proof}

\begin{proposition}\label{thm:negativecycle}
For $a\ge a_0$, the following conditions are equivalent:
\begin{enumerate}[label=\textup{(\roman*)}]
\item $\exists u:V\to\R$ such that $u\le T_a u$; equivalently, a network $a$-subsolution exists.
\item Every closed walk $C$ satisfies $\sigma_a(C)\ge0$, or equivalently, $S_a(x,x)\ge0$ for every $x\in V$.
\item $S_a(x,y)\in\R$ for all $(x,y)\in V\times V$.
\item $\exists(x,y)\in V\times V$ such that $S_a(x,y)>-\infty$.
\end{enumerate}
When these conditions hold, $S_a(z,\cdot)$ is a subsolution for every $z\in V$, and
\begin{equation}\label{eq:roundtrip}
S_a(x,y)+S_a(y,x)\ge0\qquad(x,y\in V).
\end{equation}
It suffices in \textup{(ii)} to test simple directed cycles.
\end{proposition}
\begin{proof}
The two formulations of \textup{(ii)} are equivalent because $S_a(x,x)$ is the infimum of the actions of all closed walks based at $x$.
If $u$ is a subsolution, summing its edge inequalities along any closed walk gives $0\le\sigma_a(C)$. Thus (i) implies (ii). Assume (ii), and fix paths $P_0:x\to y$ and $Q:y\to x$. Every competitor $P:x\to y$ satisfies $\sigma_a(P)+\sigma_a(Q)\ge0$, whence
\[
-\sigma_a(Q)\le S_a(x,y)\le\sigma_a(P_0)<+\infty.
\]
This proves (iii). Under (iii), the edge-concatenation inequality makes $S_a(z,\cdot)$ a subsolution for every $z\in V$, proving (i).

Clearly (iii) implies (iv). To prove the remaining implication, suppose that a closed walk $C:q\to q$ has negative action. For any $x,y$, choose connecting paths $P:x\to q$ and $Q:q\to y$. Repeating $C$ gives
\[
S_a(x,y)\le\sigma_a(PC^nQ)
=\sigma_a(P)+n\sigma_a(C)+\sigma_a(Q)\longrightarrow-\infty,
\]
contrary to (iv). This proves all the equivalences.

By \eqref{eq:triangleS} and \textup{(ii)}, $S_a(x,y)+S_a(y,x)\ge S_a(x,x)\ge0$.
\end{proof}

\begin{corollary}\label{thm:critical}
Let $c$ be the critical value defined in Definition~\ref{def:critical}.
The set of levels admitting a network or discrete subsolution is $[c,\infty)$, with $a_0\le c\le M_0$. For each closed walk $C$ define
\begin{equation}\label{eq:cyclethreshold}
c_C=\inf\{a\ge a_0:\sigma_a(C)\ge0\}.
\end{equation}
Then
\begin{equation}\label{eq:cformula}
c=\sup_C c_C,
\end{equation}
and the supremum can be taken over simple directed cycles. Every $c_C$ in this formula is already at least $a_0$.
\end{corollary}
\begin{proof}
This follows from Proposition~\ref{thm:negativecycle} and the continuity and monotonicity of the edge actions in $a$ (Proposition~\ref{prop:weights}).
\end{proof}

\begin{remark}
If every simple directed cycle has the form $e\bar e$, then each such cycle has nonnegative action at $a_0$ by \eqref{eq:reverseaction}. The cycle criterion gives $c=a_0$, and the absence of loops gives $a_0=\sup_{e\in E}a_e$. Example~\ref{ex:ladder} gives $c=0>-1/4=a_0$. On an infinite graph neither the supremum of the local thresholds nor the supremum in \eqref{eq:cformula} needs to be attained. These statements do not impose the existence of a zero-action closed walk at $c$.
\end{remark}

We next construct global solutions at every level $a\ge c$. The following functions first give subsolutions satisfying the DFE away from one vertex.
\begin{definition}\label{def:UzFz}
Fix a level satisfying the equivalent conditions of Proposition~\ref{thm:negativecycle} and a vertex $z$. Define $U_z:V\to\R$ by
\begin{equation}\label{eq:UandF}
U_z(x)=\begin{cases}0,&x=z,\\S_a(z,x),&x\ne z.\end{cases}
\end{equation}
\end{definition}

\begin{proposition}\label{prop:Uz}
The function $U_z$ is a subsolution, and
\begin{equation}\label{eq:Uz}
T_a U_z(x)=S_a(z,x)\quad(x\in V).
\end{equation}
Consequently $T_a U_z=U_z$ off $z$, while $T_a U_z(z)=S_a(z,z)$. In particular, $U_z$ is a global solution exactly when $S_a(z,z)=0$.
\end{proposition}
\begin{proof}
The hypotheses in Definition~\ref{def:UzFz} and Proposition~\ref{thm:negativecycle} ensure that $S_a$ is real-valued and every closed walk has nonnegative action. Thus $U_z$ is real-valued. Fix $x\in V$; its incoming edge set is finite and nonempty, so $T_aU_z(x)$ is a finite attained minimum.

We first prove $S_a(z,x)\ge T_aU_z(x)$. Let $P=(e_1,\ldots,e_N)$ be any path from $z$ to $x$, and let $e=e_N$ be its last edge. If $N=1$, then $o(e)=z$ and $\sigma_a(P)=\sigma_a(e)=U_z(o(e))+\sigma_a(e)$. If $N\ge2$, its prefix $Q=(e_1,\ldots,e_{N-1})$ is a path from $z$ to $o(e)$. When $o(e)\ne z$, the definition of the action potential gives $\sigma_a(Q)\ge S_a(z,o(e))=U_z(o(e))$. When $o(e)=z$, the prefix is a closed walk and instead has $\sigma_a(Q)\ge0=U_z(z)$. Therefore, in every case,
\[
\sigma_a(P)\ge U_z(o(e))+\sigma_a(e)
\ge\min_{t(f)=x}\{U_z(o(f))+\sigma_a(f)\}=T_aU_z(x).
\]
Taking the infimum over all such $P$ proves the desired lower bound. This includes $x=z$, since the argument applies to every return path.

For the reverse bound, fix any edge $e$ with $t(e)=x$. If $o(e)=z$, the edge alone is a competitor, so
\[
S_a(z,x)\le\sigma_a(e)=U_z(o(e))+\sigma_a(e).
\]
This also applies when $e$ is a loop at $z$. If $o(e)\ne z$, fix $\varepsilon>0$. Finiteness of $S_a(z,o(e))$ supplies a path $Q_\varepsilon:z\to o(e)$ with action less than $S_a(z,o(e))+\varepsilon$. Appending $e$ produces a valid path from $z$ to $x$, whence
\[
S_a(z,x)\le\sigma_a(Q_\varepsilon e)
=\sigma_a(Q_\varepsilon)+\sigma_a(e)
<U_z(o(e))+\sigma_a(e)+\varepsilon.
\]
Letting $\varepsilon\downarrow0$ proves the same bound in this case. It holds for every incoming edge, so taking their minimum gives $S_a(z,x)\le T_aU_z(x)$. Together with the first bound, this proves \eqref{eq:Uz} without assuming that any action-potential infimum is attained.

Finally, the definition of $U_z$ and the identity just proved give
\[
T_aU_z(x)-U_z(x)=
\begin{cases}0,&x\ne z,\\S_a(z,z),&x=z.\end{cases}
\]
Every return path has nonnegative action, so $S_a(z,z)\ge0$. Therefore $T_aU_z(x)-U_z(x)\ge0$ at every vertex, proving $U_z\le T_aU_z$. Equality holds away from $z$, and holds at $z$ exactly when $S_a(z,z)=0$. This proves the remaining assertions.
\end{proof}

\begin{proposition}\label{prop:Fz}
Let $J_z(x)$ be the least action of a single edge from $z$ to $x$, or $+\infty$ if there is no such edge. Then
\begin{equation}\label{eq:rawDP}
S_a(z,x)=\min\{J_z(x),\ T_a\bigl(S_a(z,\cdot)\bigr)(x)\}.
\end{equation}
Thus $S_a(z,\cdot)$ is a subsolution, but it need not be a solution away from $z$. It satisfies Bellman equality wherever there is no edge from $z$ to the point under consideration.
\end{proposition}
\begin{proof}
Separate the competitors into paths of length one and paths of length at least two. The first family has infimum $J_z(x)$. In the second family, removing the last edge leaves a path, so the second infimum is
\[
\begin{aligned}
&\min_{t(e)=x}\left\{\inf_{Q:z\to o(e),\ |Q|\ge1}\sigma_a(Q)+\sigma_a(e)\right\}\\
&\quad=\min_{t(e)=x}\{S_a(z,o(e))+\sigma_a(e)\}
=T_a\bigl(S_a(z,\cdot)\bigr)(x).
\end{aligned}
\]
Taking the smaller of the two contributions proves \eqref{eq:rawDP}. In particular $S_a(z,x)\le T_a\bigl(S_a(z,\cdot)\bigr)(x)$, with equality whenever $J_z(x)=+\infty$.
\end{proof}

\begin{theorem}[Existence of solutions]\label{thm:existence}
For $a\ge a_0$, the DFE has a global solution if and only if $a\ge c$. The stationary Hamilton--Jacobi equation on the network likewise has a global viscosity solution precisely at the levels $a\ge c$.
\end{theorem}
\begin{proof}
A solution is a subsolution, so Corollary~\ref{thm:critical} excludes $a<c$. Fix $a\ge c$ and a vertex $o$. Choose vertices $z_n$ leaving every finite set, using Lemma~\ref{lem:finiteballs}, and put
\[
u_n(x)=U_{z_n}(x)-U_{z_n}(o).
\]
Proposition~\ref{prop:Uz} and invariance under addition of constants give $u_n\le T_au_n$. Domination and $u_n(o)=0$ imply
\[
-S_a(x,o)\le u_n(x)\le S_a(o,x)\qquad(x\in V).
\]
These bounds are finite. Since $V$ is countable, successive subsequence choices at its vertices and a diagonal selection give a subsequence converging pointwise to a real-valued function $u$, with $u(o)=0$.

For each fixed $x$, we have $z_n\ne x$ for all sufficiently large $n$, and Proposition~\ref{prop:Uz} gives $u_n(x)=T_au_n(x)$. Passing to the limit through the finite incoming minimum yields
\[
\begin{aligned}
u(x)&=\lim_{n\to\infty}u_n(x)
=\lim_{n\to\infty}\min_{t(e)=x}\{u_n(o(e))+\sigma_a(e)\}\\
&=\min_{t(e)=x}\lim_{n\to\infty}\{u_n(o(e))+\sigma_a(e)\}\\
&=\min_{t(e)=x}\{u(o(e))+\sigma_a(e)\}=T_au(x).
\end{aligned}
\]
Thus $u$ is a global DFE solution. Theorem~\ref{thm:trace} supplies its unique network viscosity extension. Conversely, every network solution has a DFE trace and is a network subsolution, so it cannot exist below $c$.
\end{proof}

\subsection{Semistatic and calibrated paths}\label{sec:calibratedpaths}
Having established existence, we study the paths associated with solutions. Their recurrence or escape will distinguish the uniqueness and representation results below.
\begin{definition}\label{def:semistatic}
Fix $a\ge c$. A finite path is semistatic if every subpath realizes $S_a$ between its endpoints. A backward infinite path, with its edges specified, is written as
\[
\mathbf r=(\cdots\longrightarrow x_{-2}\longrightarrow x_{-1}\longrightarrow x_0).
\]
Denote its segment from $x_{-m}$ to $x_{-n}$ by $P_{m,n}$, for $m>n\ge0$. The path is semistatic if
\[
\sigma_a(P_{m,n})=S_a(x_{-m},x_{-n})\qquad(m>n\ge0).
\]
We use \emph{ray} for a backward infinite path and \emph{simple ray} when all its vertices are distinct.
\end{definition}
A finite path is semistatic exactly when the whole path realizes the action potential: otherwise replacing a non-minimizing subpath would improve it.

\begin{theorem}\label{thm:ray}
For every $a\ge c$ and every $x_0\in V$, there exists a simple backward semistatic ray ending at $x_0$. It leaves every finite vertex set.
\end{theorem}
\begin{proof}
Choose vertices $z_k$ with $\db(z_k,x_0)\to\infty$, and paths $P_k:z_k\to x_0$ satisfying
\[
S_a(z_k,x_0)\le\sigma_a(P_k)<S_a(z_k,x_0)+k^{-1}.
\]
Cycle deletion makes the paths simple without invalidating this estimate. Their lengths tend to infinity because $|P_k|\ge\db(z_k,x_0)$.

We now construct the ray by fixing successive edges, starting at $x_0$ and proceeding backward. Put $I_0=\N$. Since only finitely many edges enter $x_0$, one edge $e_1:x_{-1}\to x_0$ is the last edge of $P_k$ for infinitely many $k$; let $I_1\subset I_0$ be an infinite set of those indices. Suppose that an infinite set $I_m$ has been chosen so that all $P_k$, $k\in I_m$, have the same last $m$ edges
\[
(e_m,\ldots,e_1),\qquad e_i:x_{-i}\to x_{-(i-1)}
\quad(1\le i\le m).
\]
Because $|P_k|\to\infty$, only finitely many indices in $I_m$ have $|P_k|<m+1$. Discard them. For every remaining index, the edge immediately preceding this common terminal segment enters $x_{-m}$. There are only finitely many such edges, so one of them, denoted by $e_{m+1}:x_{-(m+1)}\to x_{-m}$, occurs for infinitely many indices. These indices form an infinite set $I_{m+1}\subset I_m$.

Choose strictly increasing indices $k_j\in I_j$. For every fixed $m$, nesting gives
\[
j\ge m\quad\Longrightarrow\quad k_j\in I_m,
\qquad \text{the last $m$ edges of }P_{k_j}\text{ are }(e_m,\ldots,e_1).
\]
Hence these compatible terminal segments define the backward infinite path
\[
\mathbf r=(\cdots\xrightarrow{e_3}x_{-2}
\xrightarrow{e_2}x_{-1}\xrightarrow{e_1}x_0).
\]
Each finite terminal segment occurs in a simple $P_{k_j}$ and is therefore simple. Any two vertices of $\mathbf r$ lie in one such segment, so all vertices of $\mathbf r$ are distinct.

Suppose a segment $P_{m,n}$ of this ray could be replaced by a path with an action saving $\varepsilon>0$. For $j\ge m$, the segment occurs in $P_{k_j}$ by the preceding construction. Choose such a $j$ also satisfying $k_j^{-1}<\varepsilon$. Making the replacement produces a competitor $P_{k_j}':z_{k_j}\to x_0$ with
\[
\sigma_a(P_{k_j}')\le\sigma_a(P_{k_j})-\varepsilon
<S_a(z_{k_j},x_0)+k_j^{-1}-\varepsilon<S_a(z_{k_j},x_0),
\]
a contradiction. Thus the limit is semistatic. Since it is simple, it visits every finite vertex set only finitely often.
\end{proof}

\begin{lemma}\label{lem:repetition}
For a backward infinite semistatic path,
\[
x_{-m}=x_{-n}=q,\quad m>n
\quad\Longrightarrow\quad
\sigma_a(P_{m,n})=S_a(q,q)=0.
\]
\end{lemma}
\begin{proof}
Choose $k>m$. The two segments from $x_{-k}$ to the occurrences of $q$ have the same action by semistaticity. Additivity therefore gives
\[
\sigma_a(P_{m,n})
=\sigma_a(P_{k,n})-\sigma_a(P_{k,m})
=S_a(x_{-k},q)-S_a(x_{-k},q)=0.
\]
The return segment is itself semistatic, so its action equals $S_a(q,q)$.
\end{proof}

\begin{definition}[Calibration]\label{def:calibration}
Let $a\ge c$ and let $u$ be a discrete $a$-subsolution. An edge $e$ calibrates $u$ if
\[
u(t(e))-u(o(e))=\sigma_a(e).
\]
A finite or backward infinite path is $u$-calibrated if each of its edges calibrates $u$.
\end{definition}

\begin{proposition}\label{prop:calibrated}
If $u=T_a u$, then for every $x_0\in V$ there is a backward path satisfying
\[
\sigma_a(P_{m,n})=u(x_{-n})-u(x_{-m})
=S_a(x_{-m},x_{-n})\qquad(m>n\ge0).
\]
Every calibrated path is semistatic, and each repeated vertex lies on an actual zero-action closed walk. For any fixed backward calibrated path, either some vertex occurs infinitely often or the path leaves every finite set.
\end{proposition}
\begin{proof}
Fix $x_0\in V$. For $j\ge1$, once $x_{-(j-1)}$ has been chosen, select an edge $e_j$ attaining the minimum in $T_a u(x_{-(j-1)})$. Such an edge exists because the set of incoming edges is finite and nonempty. Set $x_{-j}=o(e_j)$. Since $u=T_a u$, we have
\[
u(x_{-(j-1)})-u(x_{-j})=\sigma_a(e_j).
\]
Repeating this construction gives a backward $u$-calibrated path ending at $x_0$.

For any calibrated path, summing the calibration equalities along a finite segment $P$ from $x$ to $y$ gives $\sigma_a(P)=u(y)-u(x)$ by cancellation of the intermediate values. By Lemma~\ref{lem:domination}, $u(y)-u(x)\le S_a(x,y)$. The segment $P$ is itself a competitor in the definition of $S_a(x,y)$, so
\[
\sigma_a(P)=u(y)-u(x)\le S_a(x,y)\le\sigma_a(P).
\]
Thus every such segment realizes the action potential. This proves semistaticity and gives the stated identity for each $P_{m,n}$ on the path constructed above. If a vertex $q$ occurs twice, the segment between those occurrences is a closed walk of action $u(q)-u(q)=0$.

Finally, suppose that each vertex of a fixed backward calibrated path occurs only finitely often. For any finite set $K\subset V$, the indices $n$ with $x_{-n}\in K$ form a finite union of finite sets. Hence $x_{-n}\notin K$ for all sufficiently large $n$, as claimed.
\end{proof}

\subsection{The Aubry set and prescribed data}\label{sec:discreteAubry}\label{sec:uniqueness}\label{sec:discretePeierls}
The Aubry set identifies the vertices and edges on which all critical subsolutions satisfy the same action equalities. This gives the data used in the first uniqueness result.
\begin{definition}[Aubry vertices and edges]\label{def:Aubry}
At the critical level, define the projected Aubry set and the set of vertices on actual zero-action closed walks by
\begin{align}
\A_c^V&=\{x\in V:S_c(x,x)=0\},\label{eq:AubryV}\\
\A_c^0&=\{x\in V:\text{some closed walk based at }x
\text{ has action }0\}.\label{eq:Aubry0}
\end{align}
Define $\delta_c:E\to\R$ and $\A_c^E$ by
\begin{equation}\label{eq:delta}
\delta_c(e)=\sigma_c(e)+S_c(t(e),o(e)),\qquad
\A_c^E=\{e\in E:\delta_c(e)=0\}.
\end{equation}
\end{definition}

\begin{remark}
If $a>c$, the set $\{x\in V:S_a(x,x)=0\}$ is empty. Indeed, fix $x\in V$. Since only finitely many edges leave $x$ and each edge action is strictly increasing in $a$,
\[
\eta_x:=\min_{o(e)=x}\bigl(\sigma_a(e)-\sigma_c(e)\bigr)>0.
\]
For every closed walk $C$ based at $x$, the action of its first edge increases by at least $\eta_x$ from level $c$ to level $a$. Since $\sigma_c(C)\ge0$ by Proposition~\ref{thm:negativecycle}, it follows that $\sigma_a(C)\ge\sigma_c(C)+\eta_x\ge\eta_x$. Taking the infimum over $C$ gives $S_a(x,x)\ge\eta_x>0$.
\end{remark}

\begin{proposition}\label{thm:Aubry}
$\delta_c(e)\ge0$ for every $e\in E$, both endpoints of each Aubry edge are Aubry vertices, and
\begin{equation}\label{eq:Aubryedges}
\begin{aligned}
\A_c^0\subseteq\A_c^V
  &=\{t(e):e\in\A_c^E\}=\{o(e):e\in\A_c^E\}\\
  &=\{z\in V:U_z(\cdot)\text{ is a critical solution}\}.
\end{aligned}
\end{equation}
For every $e\in E$,
\[
e\in\A_c^E
\quad\Longleftrightarrow\quad
u(t(e))-u(o(e))=\sigma_c(e)\quad\text{for every }u\le T_cu.
\]
Consequently $S_c(z,\cdot)$ is a critical solution for every $z\in\A_c^V$.
\end{proposition}
\begin{proof}
Concatenating $e:x\to y$ with a return path gives a closed walk of nonnegative action, and taking the infimum over all such return paths yields $\delta_c(e)\ge0$. If $\delta_c(e)=0$, nearly minimizing return paths can be concatenated with $e$ in either order, giving
\[
0\le S_c(x,x)\le\delta_c(e)=0,
\qquad 0\le S_c(y,y)\le\delta_c(e)=0.
\]
Thus both endpoints are Aubry.

Conversely, let $x\in\A_c^V$ and choose closed walks $C_n$ based at $x$ with actions tending to zero. By local finiteness, a subsequence has a common last edge $e$. Let $Q_n$ be the prefix obtained by removing $e$. If $|Q_n|\ge1$ along a subsequence, then
\[
0\le\delta_c(e)=\sigma_c(e)+S_c(x,o(e))
\le\sigma_c(e)+\sigma_c(Q_n)=\sigma_c(C_n)\longrightarrow0.
\]
Otherwise infinitely many walks consist of the same loop $e$, which must have zero action; since $x$ is Aubry, $\delta_c(e)=0$ again. The argument with first edges proves the origin equality in \eqref{eq:Aubryedges}. The inclusion $\A_c^0\subseteq\A_c^V$ follows directly from the definition.

For a non-loop edge $e:x\to y$, domination gives
\[
-S_c(y,x)\le u(y)-u(x)\le\sigma_c(e).
\]
When $\delta_c(e)=0$, the bounds agree and every critical subsolution calibrates $e$. When $\delta_c(e)>0$, the subsolution $U_y$ has increment $-S_c(y,x)<\sigma_c(e)$, proving the converse. For a loop, every increment is zero, and $\delta_c(e)=0$ exactly when $\sigma_c(e)=0$: here $0\le S_c(x,x)\le\sigma_c(e)$. This also proves rigidity for loops. Finally, if $z\in\A_c^V$, then $U_z=S_c(z,\cdot)$, so this function is a solution by Proposition~\ref{prop:Uz}.
\end{proof}

For Tonelli Lagrangians on manifolds, a point $x$ belongs to the projected Aubry set precisely when the Peierls barrier satisfies $h_c(x,x)=0$ \cite[Section~6]{Mather}. Proposition~\ref{thm:Peierls} shows that, for the discrete barrier defined below, this criterion is equivalent at each vertex $x$ to the condition $S_c(x,x)=0$ defining $\A_c^V$.

\begin{definition}[Peierls barrier]\label{def:Peierls}
For $x,y\in V$ and $N\ge1$, set
\begin{equation}\label{eq:Peierls}
S_c^{\ge N}(x,y)=\inf_{P:x\to y,\ |P|\ge N}\sigma_c(P),\qquad
h_c(x,y)=\lim_{N\to\infty}S_c^{\ge N}(x,y).
\end{equation}
The function $h_c$ is the Peierls barrier for finite paths, and its diagonal zero set is $\A_c^P=\{x\in V:h_c(x,x)=0\}$.
\end{definition}
The limit exists by monotonicity, belongs to $\R\cup\{+\infty\}$, and is at least $S_c(x,y)$.

\begin{proposition}[Aubry equality]\label{thm:Peierls}
One has
\begin{equation}\label{eq:threeAubry}
\A_c^0\subseteq\A_c^V=\A_c^P.
\end{equation}
If either endpoint is in $\A_c^V$, then $h_c(x,y)=S_c(x,y)$. On a finite graph all three sets in \eqref{eq:threeAubry} agree; on an infinite locally finite network the first inclusion can be strict.
\end{proposition}
\begin{proof}
Since $0\le S_c(x,x)\le h_c(x,x)$, vanishing of the barrier implies the Aubry condition. Conversely, if $S_c(x,x)=0$, choose a closed walk $C_N$ at $x$ with action less than $N^{-2}$. Repeating it $N$ times gives
\[
|C_N^N|\ge N,\qquad
0\le S_c^{\ge N}(x,x)\le N\sigma_c(C_N)<N^{-1}.
\]
Passing to the limit proves $h_c(x,x)=0$.

If $x$ is Aubry, choose a path $P:x\to y$ of action at most $S_c(x,y)+\varepsilon$. The preceding construction supplies, for every $N$, a closed walk $C$ at $x$ with length at least $N$ and action less than $\varepsilon$. Hence
\[
S_c(x,y)\le S_c^{\ge N}(x,y)\le\sigma_c(CP)<S_c(x,y)+2\varepsilon.
\]
Let $N\to\infty$ and then $\varepsilon\downarrow0$. 

On a finite graph, the equality $\A_c^0=\A_c^V$ follows from \cite[Lemma~6.20]{SS18}. Example~\ref{ex:ladder} shows that this conclusion can fail on an infinite network.
\end{proof}

When the Aubry set is nonempty, we first construct a critical subsolution for which the Bellman inequality is strict at every vertex outside $\A_c^V$. We then ask whether two critical solutions that agree on the Aubry set must agree on all of $V$. On an infinite graph, even values on the whole Aubry set may not determine a solution. We construct the maximal extension of admissible data, then state a recurrence condition under which a solution with those data equals that extension.

\begin{proposition}[Strict subsolutions]\label{thm:strictsubsolution}
There exists $u_*\le T_cu_*$ such that
\[
u_*(t(e))-u_*(o(e))
\begin{cases}
=\sigma_c(e),&e\in\A_c^E,\\
<\sigma_c(e),&e\notin\A_c^E.
\end{cases}
\]
At every $x\notin\A_c^V$, one has $T_cu_*(x)>u_*(x)$. No uniform positive gap over all such vertices is asserted.
\end{proposition}
\begin{proof}
If every edge is Aubry, any critical subsolution suffices. Otherwise enumerate the non-Aubry edges as $e_j$, and choose a critical subsolution  $u_j$ strict on $e_j$, normalized by $u_j(o)=0$ (for example, consider $U_{t(e)}(\cdot)-U_{t(e)}(o)$). Domination gives the uniform coordinate bounds
\begin{equation}\label{eq:coordinateboundS}
-S_c(x,o)\le u_j(x)\le S_c(o,x).
\end{equation}
Choose positive coefficients $\lambda_j$ summing to one, with $\lambda_j=2^{-j}$ in the countably infinite case, and set $u_* =\sum_j\lambda_j u_j$. The bounds ensure absolute convergence at each vertex. Moreover, the slack on any edge is
\[
\sigma_c(e)-[u_*(t(e))-u_*(o(e))]
=\sum_j\lambda_j\bigl(\sigma_c(e)-[u_j(t(e))-u_j(o(e))]\bigr)\ge0.
\]
For $e=e_k$, the $k$th term is positive; on an Aubry edge, all terms vanish by rigidity. This proves the edge assertions. If $x\notin\A_c^V$, then every edge entering $x$ lies outside $\A_c^E$ by \eqref{eq:Aubryedges}. Since only finitely many edges enter $x$, the strict edge inequalities give
\[
T_cu_*(x)-u_*(x)
=\min_{t(e)=x}\bigl\{\sigma_c(e)-[u_*(x)-u_*(o(e))]\bigr\}>0. \qedhere
\]
\end{proof}

\begin{definition}\label{def:Aubrydata}
A function $g:\A_c^V\to\R$ is admissible if
\begin{equation}\label{eq:admissibledata}
g(y)-g(z)\le S_c(z,y)\qquad(z,y\in\A_c^V).
\end{equation}
\end{definition}

\begin{theorem}\label{thm:Aubrydata}
Suppose $\A_c^V\ne\varnothing$ and $g$ is admissible in the sense of Definition~\ref{def:Aubrydata}. Then
\begin{equation}\label{eq:Aubryextension}
u_g(x)=\inf_{z\in\A_c^V}\{g(z)+S_c(z,x)\}
\end{equation}
is a finite critical solution extending $g$, and is maximal among critical subsolutions with that trace. It need not be the only critical solution with that trace.
\end{theorem}
\begin{proof}
Fix $z_0\in\A_c^V$. Admissibility gives $g(z)\ge g(z_0)-S_c(z,z_0)$, and the triangle inequality bounds $S_c(z,z_0)$ by $S_c(z,x)+S_c(x,z_0)$. Taking the infimum over $z\in\A_c^V$ gives
\[
u_g(x)\ge g(z_0)-S_c(x,z_0).
\]
Thus $u_g$ is real-valued. At an Aubry vertex $x$, admissibility bounds every term below by $g(x)$, while its own zero-diagonal term gives equality. Hence $u_g$ extends $g$.

For every $z\in\A_c^V$, the function $g(z)+S_c(z,\cdot)$ is a global solution by Proposition~\ref{thm:Aubry}. The finite incoming minimum commutes with the infimum over $z\in\A_c^V$, so
\[
\begin{aligned}
T_cu_g(x)
&=\min_{t(e)=x}\inf_{z\in\A_c^V}
\{g(z)+S_c(z,o(e))+\sigma_c(e)\}\\
&=\inf_{z\in\A_c^V}T_c\bigl(g(z)+S_c(z,\cdot)\bigr)(x)
=u_g(x).
\end{aligned}
\]
Finally, any critical subsolution $v$ with trace $g$ satisfies $v(x)\le g(z)+S_c(z,x)$ for every $z\in\A_c^V$. Taking the infimum proves maximality. Nonuniqueness among solutions is established in Example~\ref{ex:Aubrydata}.
\end{proof}

\begin{proposition}\label{prop:recurrenceuniqueness}
A critical solution $u$ satisfies the \emph{recurrence assumption} if, for every $x\in V$, at least one backward $u$-calibrated path ending at $x$ meets $\A_c^V$. Under this assumption,
\begin{equation}\label{eq:recurrencerepresentation}
u(x)=\inf_{z\in\A_c^V}\{u(z)+S_c(z,x)\}.
\end{equation}
\end{proposition}
\begin{proof}
Domination gives $u(x)\le u(z)+S_c(z,x)$ for every Aubry vertex $z$. By the recurrence assumption, a calibrated path from $x$ reaches such a vertex. If it does so at a strictly negative index, its terminal segment $P$ satisfies
\[
u(x)=u(z)+\sigma_c(P)=u(z)+S_c(z,x).
\]

Otherwise, $x$ itself belongs to $\A_c^V$, and the term $z=x$ gives equality since $S_c(x,x)=0$. Thus one term attains the domination bound, proving \eqref{eq:recurrencerepresentation}. The right-hand side depends only on the Aubry trace.
\end{proof}

On a finite graph, every backward calibrated path repeats a vertex, which belongs to $\A_c^V$ by Proposition~\ref{prop:calibrated}. The recurrence assumption thus holds for every critical solution, so its Aubry trace determines it uniquely. On an infinite graph, $\A_c^V$ may be empty (Example~\ref{ex:empty}). In Example~\ref{ex:Aubrydata}, two distinct critical solutions agree on the nonempty Aubry set, and one of them fails the recurrence assumption.

Since Aubry data alone need not determine a critical solution on an infinite graph, we next introduce extended static classes and Busemann functions. We will show how to recover a solution from the Busemann functions of its backward calibrated paths and its values at their terminal vertices.

\subsection{The extended static classes}\label{sec:staticclasses}\label{sec:potentialcompactification}\label{sec:extendedstatic}
\begin{definition}\label{def:Phiandd}
For $a\ge c$, define $\Phi_a,d_a:V\times V\to\R$ by
\begin{equation}\label{eq:Phi}
\Phi_a(x,y)=\begin{cases}0,&x=y,\\S_a(x,y),&x\ne y,\end{cases}
\qquad d_a(x,y)=\Phi_a(x,y)+\Phi_a(y,x).
\end{equation}
In fact, we can also consider it as
\begin{equation}
	\Phi_a(x,y)=\inf\{\sigma_a(P):P:x\to y,\quad 0\le |P|<\infty\}.
\end{equation}
\end{definition}
Thus $U_z=\Phi_a(z,\cdot)$. The paths defining $S_a$ in Definition~\ref{def:potential} satisfy $|P|\ge1$. The next proposition proves that $d_a$ is a pseudometric.

\begin{proposition}\label{prop:Phi}
The potential $\Phi_a$ satisfies the triangle inequality. The function $d_a$ is a finite pseudometric on $V$. If $x\ne y$ and $d_c(x,y)=0$, then $x,y\in\A_c^V$. Consequently
\begin{equation}\label{eq:quotient}
V/d_c=(\A_c^V/d_c)\ \sqcup\ \{\{x\}:x\notin\A_c^V\}.
\end{equation}
\end{proposition}
\begin{proof}
For three pairwise distinct vertices, the triangle inequality is that of $S_a$. If the intermediate vertex equals an endpoint it is equality. The only remaining case has coinciding endpoints and reduces to $0\le S_a(x,y)+S_a(y,x)$. These observations establish the triangle inequality for $\Phi_a$ in every case.

Nonnegativity, symmetry, and the zero diagonal of $d_a$ follow directly from its definition. Adding the two directed triangle inequalities gives
\[
d_a(x,z)\le\Phi_a(x,y)+\Phi_a(y,z)+\Phi_a(z,y)+\Phi_a(y,x)
=d_a(x,y)+d_a(y,z).
\]
Finally, if $x\ne y$ and $d_c(x,y)=0$, then
\[
0\le S_c(x,x)\le S_c(x,y)+S_c(y,x)=0,
\]
and the same argument applies at $y$. Only Aubry vertices can therefore lie in a non-singleton zero-distance class, proving \eqref{eq:quotient}.
\end{proof}

\begin{definition}[Static classes]\label{def:static}
Two Aubry vertices $x,y\in\A_c^V$ belong to the same static class if
\[
d_c(x,y)=0,
\quad\text{equivalently}\quad S_c(x,y)+S_c(y,x)=0.
\]
The static classes form the quotient $\A_c^V/d_c$.
\end{definition}
Proposition~\ref{prop:Phi} makes this an equivalence relation. The larger quotient $V/d_c$ also contains one singleton for each non-Aubry vertex; these singletons are not static classes.

Note that a backward infinite path is semistatic in the sense of Definition~\ref{def:semistatic} if and only if each of its finite segments $P:x\to y$ satisfies $\sigma_a(P)=\Phi_a(x,y)$.

The compactness argument used in Theorem~\ref{thm:existence} also records limits of normalized action potentials. We now organize these functions in a compactification, in order to describe critical solutions and their Busemann representations.
\begin{definition}[Backward potential compactification]\label{def:compactification}
For $u,v\in\R^V$, write $u\sim v$ if $u-v$ is constant, and denote the class of $u$ by $[u]$. Equip $\R^V/{\sim}$ with the quotient topology induced by the product topology on $\R^V$. For $a\ge c$, the backward potential compactification is the closure in this quotient given by
\[
\M_a^-=\overline{\{[\Phi_a(z,\cdot)]:z\in V\}}.
\]
Fix the base vertex $o$. The map $[u]\mapsto u-u(o)$ identifies the quotient homeomorphically with $\{f\in\R^V:f(o)=0\}$ in the topology of pointwise convergence. The representative of $[\Phi_a(z,\cdot)]$ vanishing at $o$ is
\begin{equation}\label{eq:normalized}
f_{a,z}^-(x)=\Phi_a(z,x)-\Phi_a(z,o).
\end{equation}
At $a=c$ we abbreviate $f_z^-=f_{c,z}^-$.
\end{definition}
Unless another normalization is specified, we identify classes with their representatives vanishing at $o$. Convergence in $\M_a^-$ is pointwise convergence of these representatives, equivalently uniform convergence on each finite subset of $V$. The superscript records that the first argument of $\Phi_a$ varies in this backward construction.

\begin{proposition}\label{thm:compactification}
For every $a\ge c$, $\M_a^-$ is a compact metrizable space of classes of dominated functions modulo additive constants. The normalized potentials satisfy
\begin{equation}\label{eq:compactbounds}
-\Phi_a(x,o)\le f_{a,z}^-(x)\le\Phi_a(o,x),
\end{equation}
and
\begin{equation}\label{eq:injectivity}
f_{a,z}^-=f_{a,w}^-\quad\Longleftrightarrow\quad d_a(z,w)=0.
\end{equation}
The map $[z]\mapsto[\Phi_a(z,\cdot)]$ therefore defines an injection of $V/d_a$ into $\M_a^-$ with dense image. More precisely,
\begin{equation}\label{eq:oscillation}
\osc_V(f_{a,z}^--f_{a,w}^-)=d_a(z,w),\qquad
|f_{a,z}^-(x)-f_{a,w}^-(x)|\le d_a(z,w),
\end{equation}
where $\osc_V h=\sup_V h-\inf_V h$.
\end{proposition}
\begin{proof}
Apply the triangle inequality for $\Phi_a$ twice to obtain \eqref{eq:compactbounds}. All coordinates lie in compact intervals. Since $V$ is countable, a diagonal subsequence converges at every coordinate. The topology is metrized, for any enumeration $V=\{v_1,v_2,\ldots\}$, by
\[
\rho(f,g)=\sum_{j=1}^\infty2^{-j}\min\{1,|f(v_j)-g(v_j)|\}.
\]
Thus the closure is compact and metrizable. Normalization and each domination inequality are preserved under these limits.

Equality of the two normalized functions, evaluated at $z$ and $w$, gives
\[
\Phi_a(w,z)=\Phi_a(w,o)-\Phi_a(z,o),\qquad
\Phi_a(z,w)=\Phi_a(z,o)-\Phi_a(w,o).
\]
Adding gives $d_a(z,w)=0$. Conversely, if this distance is zero, the two triangle inequalities bound $\Phi_a(w,x)-\Phi_a(z,x)$ above by $\Phi_a(w,z)$ and below by $-\Phi_a(z,w)$, which are equal. Subtracting the same equality at $o$ proves equality of the normalized functions.

For the oscillation assertion, before normalization the difference $\Phi_a(z,x)-\Phi_a(w,x)$ lies between $-\Phi_a(w,z)$ and $\Phi_a(z,w)$. These bounds are attained at $x=z$ and $x=w$. Their difference is $d_a(z,w)$. Constants do not change oscillation, and the normalized difference vanishes at $o$, giving the pointwise bound.
\end{proof}

\begin{remark}\label{rem:topology}
With the metric induced by $d_a$ on $V/d_a$, the map $[z]\mapsto[\Phi_a(z,\cdot)]$ is a continuous injection into $\M_a^-$ with dense image by Proposition~\ref{thm:compactification}. We identify $V/d_a$ with this image as a set. Continuity of the inverse on its image does not follow, since pointwise convergence of $f_{a,z_n}^-$ to $f_{a,z}^-$ need not force $\osc_V(f_{a,z_n}^--f_{a,z}^-)=d_a(z_n,z)$ to tend to zero. In particular, the proposition does not identify $\M_a^-$ with the metric completion of $V/d_a$.
\end{remark}

\begin{corollary}\label{thm:escaping}
If $z_n$ leaves every finite set and $f_{a,z_n}^-\to f$ pointwise, then $f=T_a f$. Every escaping sequence has a subsequence giving such a limit.
\end{corollary}
\begin{proof}
The argument in the proof of Theorem~\ref{thm:existence} gives $f=T_a f$. Compactness supplies a convergent subsequence.
\end{proof}

Following the function-space construction in \cite[Section~5]{Contreras}, we retain the static classes together with the added boundary.
\begin{definition}[Extended static classes]\label{def:extended}
At the critical level, the backward extended static set is
\begin{equation}\label{eq:extended}
\A_c^-=\M_c^-\setminus((V\setminus\A_c^V)/d_c).
\end{equation}
Each $[f]\in\A_c^-$ is called an extended static class.
\end{definition}
Equivalently, this set is the disjoint union of the image of $\A_c^V/d_c$ and the added boundary $\M_c^-\setminus(V/d_c)$.

\begin{theorem}\label{thm:extended}
The extended static set is compact, and
\begin{equation}\label{eq:extendedsolutions}
\A_c^-=\{[f]\in\M_c^-:T_c f=f\}.
\end{equation}
Each representative of an extended static class extends uniquely to a critical network viscosity solution. An escaping sequence can converge to a finite vertex image only if that vertex is Aubry.
\end{theorem}
\begin{proof}
The condition $T_cf=f$ is independent of the representative since $T_c(f+C)=T_cf+C$ for every constant $C$. For $z\in V$, Proposition~\ref{prop:Uz} gives
\[
T_cf_z^-(x)-f_z^-(x)=
\begin{cases}S_c(z,z),&x=z,\\0,&x\ne z.\end{cases}
\]
Consequently $T_cf_z^-=f_z^-$ if and only if $z\in\A_c^V$.

For $f\in\M_c^-\setminus(V/d_c)$, choose $f_{z_n}^-\to f$. The sequence $(z_n)$ leaves every finite set: otherwise some finite set contains infinitely many $z_n$, and a constant subsequence would imply $f=f_z^-$ for some $z\in V$, a contradiction. Corollary~\ref{thm:escaping} gives $T_cf=f$. Together with the displayed identity this proves \eqref{eq:extendedsolutions}.

For each $x$, the functional $f\mapsto T_cf(x)-f(x)$ is continuous in the pointwise topology because the incoming minimum is finite. Therefore the RHS in \eqref{eq:extendedsolutions} is closed, and $\A_c^-$ is compact. If $(z_n)$ leaves every finite set and $f_{z_n}^-\to f_z^-$, Corollary~\ref{thm:escaping} gives $0=(T_cf_z^-)(z)-f_z^-(z)=S_c(z,z)$, so $z\in\A_c^V$.
\end{proof}

\subsection{Representation of solutions by Busemann functions}\label{sec:Busemannfunctions}\label{sec:representation}
In this subsection, we construct Busemann functions as limits of normalized action potentials along backward semistatic paths (Proposition~\ref{thm:Busemann}). We then represent each DFE solution at level $a\ge c$ in terms of the Busemann functions of its backward calibrated paths.

\begin{proposition}\label{thm:Busemann}
Let $a\ge c$ and let $\mathbf r=(\cdots\longrightarrow x_{-2}\longrightarrow x_{-1}\longrightarrow x_0)$ be a backward semistatic path ending at $x_0$. Then
\begin{equation}\label{eq:Busemann}
b_{\mathbf r}(x)=\lim_{n\to\infty}
\bigl[\Phi_a(x_{-n},x)-\Phi_a(x_{-n},x_0)\bigr]
\end{equation}
exists and is finite. The terms decrease pointwise; $b_{\mathbf r}(x_0)=0$, $T_ab_{\mathbf r}=b_{\mathbf r}$, and $\mathbf r$ calibrates $b_{\mathbf r}$. The limit is unchanged if both occurrences of $\Phi_a$ are replaced by $S_a$.

Among all $a$-subsolutions vanishing at $x_0$ and calibrated by $\mathbf r$, the function $b_{\mathbf r}$ is pointwise maximal.
\end{proposition}
\begin{proof}
Let $e_j:x_{-j}\to x_{-(j-1)}$ be the edges of $\mathbf r$. For integers $n>k\ge0$, denote its segment from $x_{-n}$ to $x_{-k}$ by
\[
P_{n,k}=(e_n,e_{n-1},\ldots,e_{k+1}).
\]
In particular, $P_{n,0}$ ends at $x_0$ and $P_{n+1,n}$ consists of the single edge $e_{n+1}$.

Set $b_n(x)=\Phi_a(x_{-n},x)-\Phi_a(x_{-n},x_0)$ for $n\ge1$. By semistaticity, $\Phi_a(x_{-n},x_{-k})=\sigma_a(P_{n,k})$. By additivity and the triangle inequality,
\[
\begin{aligned}
\Phi_a(x_{-(n+1)},x_0)
&=\sigma_a(P_{n+1,n})+\Phi_a(x_{-n},x_0),\\
\Phi_a(x_{-(n+1)},x)
&\le\sigma_a(P_{n+1,n})+\Phi_a(x_{-n},x).
\end{aligned}
\]
Subtracting and applying the triangle inequalities through $x$ and $x_0$ yields
\[
-\Phi_a(x,x_0)\le b_{n+1}(x)\le b_n(x)\le\Phi_a(x_0,x).
\]
Thus $b_n\downarrow b_{\mathbf r}$ pointwise with finite values and $b_{\mathbf r}(x_0)=0$. Moreover, $b_n(y)-b_n(x)\le\Phi_a(x,y)$ passes to the limit, so $b_{\mathbf r}$ is a subsolution by Lemma~\ref{lem:domination}.

For $n>k\ge1$, semistaticity gives
\[
b_n(x_{-k})=\sigma_a(P_{n,k})-\sigma_a(P_{n,0})
=-\sigma_a(P_{k,0}).
\]
Taking limits, subtracting at consecutive vertices, and using $b_{\mathbf r}(x_0)=0$ when $k=1$, we obtain
\[
b_{\mathbf r}(x_{-(k-1)})-b_{\mathbf r}(x_{-k})
=\sigma_a(P_{k,k-1})\qquad(k\ge1).
\]
Hence $\mathbf r$ calibrates $b_{\mathbf r}$.

To prove the DFE, suppose first that $\mathbf r$ visits some vertex $q$ infinitely often. Lemma~\ref{lem:repetition} gives $S_a(q,q)=0$, and along those occurrences $b_n=\Phi_a(q,\cdot)-\Phi_a(q,x_0)$. The same identity holds for $b_{\mathbf r}$, so Proposition~\ref{prop:Uz} implies $T_ab_{\mathbf r}=b_{\mathbf r}$. Otherwise, for each fixed $x$, eventually $x_{-n}\ne x$, and Proposition~\ref{prop:Uz} gives $T_ab_n(x)=b_n(x)$. Since only finitely many edges enter $x$,
\[
T_ab_{\mathbf r}(x)
=\min_{t(e)=x}\lim_{n\to\infty}\{b_n(o(e))+\sigma_a(e)\}
=\lim_{n\to\infty}T_ab_n(x)=b_{\mathbf r}(x).
\]

For each fixed vertex $w$, either $x_{-n}\ne w$ eventually, or $w$ occurs infinitely often and $S_a(w,w)=0$ by Lemma~\ref{lem:repetition}. Thus $\Phi_a(x_{-n},w)=S_a(x_{-n},w)$ for all sufficiently large $n$. Applying this with $w=x$ and $w=x_0$ proves that replacing both potentials in \eqref{eq:Busemann} leaves the limit unchanged.

Finally, let $v$ be a subsolution vanishing at $x_0$ and calibrated by $\mathbf r$. Calibration gives $v(x_{-n})=-\sigma_a(P_{n,0})=-\Phi_a(x_{-n},x_0)$, so domination yields
\[
v(x)\le v(x_{-n})+\Phi_a(x_{-n},x)
=-\Phi_a(x_{-n},x_0)+\Phi_a(x_{-n},x)=b_n(x).
\]
Letting $n\to\infty$ gives $v\le b_{\mathbf r}$. Since $b_{\mathbf r}$ itself has the required normalization and calibration, it is the maximal element of this class.
\end{proof}

\begin{definition}[Busemann functions]\label{def:Busemannsets}
Fix $a\ge c$. For a backward $a$-semistatic path $\mathbf r$ ending at $x_0$, let $b_{\mathbf r}$ be the Busemann function in \eqref{eq:Busemann}, with $b_{\mathbf r}(x_0)=0$. Write $[b_{\mathbf r}]$ for its class modulo additive constants and set
\[
\B_a^-:=\{[b_{\mathbf r}]:\mathbf r\text{ is a backward }a\text{-semistatic path}\}.
\]
The base vertex $o$ selects the unique representative of each class that vanishes at $o$. For $[b_{\mathbf r}]$, this representative is given by the pointwise limit
\[
b_{\mathbf r}(x)-b_{\mathbf r}(o)
=\lim_{n\to\infty}f_{a,x_{-n}}^-(x).
\]
Under the identification in Definition~\ref{def:compactification}, $\B_a^-\subseteq\M_a^-$.
\end{definition}
The limit theorem ensures that these functions are DFE solutions.

\begin{proposition}\label{prop:Busemannsubset}
One has $\B_c^-\subseteq\A_c^-$, and the image of every static class belongs to $\B_c^-$.
\end{proposition}
\begin{proof}
The approximating functions in \eqref{eq:Busemann}, after normalization at $o$, belong to $\{f_z^-:z\in V\}$, and the limit is a solution. Theorem~\ref{thm:extended} proves the inclusion. If $q\in\A_c^V$, the function $U_q=\Phi_c(q,\cdot)$ is a solution and has a calibrated backward path ending at $q$. The maximality statement in Proposition~\ref{thm:Busemann} gives $U_q\le b_{\mathbf r}$. Conversely, since $b_{\mathbf r}(q)=0$, domination from $q$ gives $b_{\mathbf r}(x)\le\Phi_c(q,x)=U_q(x)$. Thus $b_{\mathbf r}-b_{\mathbf r}(o)=f_q^-$ in $\M_c^-$.
\end{proof}
At the critical level, a repeated vertex on a semistatic path is Aubry. If a vertex $q$ occurs infinitely often, then $b_{\mathbf r}-b_{\mathbf r}(o)=f_q^-$, the image of its static class in $\M_c^-$. If every vertex occurs only finitely often, $(x_{-n})$ leaves every finite set, but this element of $\M_c^-$ may still belong to the image of $\A_c^V/d_c$. Membership in $\B_c^-$ requires representation by a single semistatic path; we do not assert that every limit of $f_z^-$ belongs to $\B_c^-$.

We represent every global DFE solution at level $a\ge c$ by the Busemann functions of its calibrated paths.
\begin{proposition}[Representation formula I]\label{thm:representation}
Let $a\ge c$ and $u=T_au$. For each vertex $x$, choose a backward $u$-calibrated path ending at $x$, and let $b_x$ denote its Busemann function normalized at $x$. For every such choice,
\begin{equation}\label{eq:representation}
u(y)=\min_{x\in V}\{u(x)+b_x(y)\}\qquad(y\in V).
\end{equation}
Each term is a global solution lying above $u$ and equal to $u$ at its indexing vertex.
\end{proposition}
\begin{proof}
Choose the paths by Proposition~\ref{prop:calibrated}. Along the path ending at $x$, calibration gives $u(x)-u(x_{-n})=\Phi_a(x_{-n},x)$, while domination bounds $u(y)-u(x_{-n})$ by $\Phi_a(x_{-n},y)$. Subtracting and passing to the Busemann limit yields
\[
u(y)-u(x)
\le\lim_{n\to\infty}[\Phi_a(x_{-n},y)-\Phi_a(x_{-n},x)]
=b_x(y).
\]
Thus $u(x)+b_x(y)\ge u(y)$ for every $x,y\in V$. Taking $x=y$ gives equality, since $b_y(y)=0$, and proves \eqref{eq:representation}. Each function $u(x)+b_x$ is a solution by Proposition~\ref{thm:Busemann} and invariance under addition of constants.
\end{proof}

\begin{definition}\label{def:Busemannsolution}
Let $a\ge c$ and $u=T_a u$ on $V$. Define
\[
\B_a^-(u):=\{[b_{\mathbf r}]:\mathbf r\text{ is a backward }u\text{-calibrated path}\}\subseteq\B_a^-.
\]
For $\alpha\in\B_a^-$ and $q\in V$, let $b_{\alpha,q}$ be the unique representative of $\alpha$ vanishing at $q$.
For each $\alpha\in\B_a^-(u)$, choose one backward $u$-calibrated path representing $\alpha$ and denote its terminal vertex by $q_\alpha$.
\end{definition}
Proposition~\ref{prop:calibrated} and Proposition~\ref{thm:Busemann} imply that $\B_a^-(u)$ is nonempty and contained in $\B_a^-$. Its elements depend only on the calibrated paths of $u$, so adding a constant to $u$ does not change this set.

If a backward $u$-calibrated path $\mathbf r$ represents $\alpha$ and ends at $q$, then $b_{\alpha,q}=b_{\mathbf r}$ since $b_{\mathbf r}(q)=0$. The representing path and its terminal vertex need not be unique, and paths representing different classes may end at the same vertex.

\begin{theorem}[Representation formula II]\label{thm:criticalrepresentation}
Let $a\ge c$ and $u=T_au$. For any choice of the paths in Definition~\ref{def:Busemannsolution},
\begin{equation}\label{eq:criticalrepresentation}
u(x)=\min_{\alpha\in\B_a^-(u)}
\{u(q_\alpha)+b_{\alpha,q_\alpha}(x)\},\qquad x\in V.
\end{equation}
\end{theorem}
\begin{proof}
Fix $\alpha\in\B_a^-(u)$ and write its chosen path as $(\cdots\to y_{-1}\to y_0=q_\alpha)$. Calibration and domination give
\[
\begin{aligned}
u(q_\alpha)-u(y_{-n})&=\Phi_a(y_{-n},q_\alpha),\\
u(x)-u(y_{-n})&\le\Phi_a(y_{-n},x).
\end{aligned}
\]
Subtracting and passing to the Busemann limit, we obtain
\[
\begin{aligned}
u(x)&\le u(q_\alpha)+\lim_{n\to\infty}
[\Phi_a(y_{-n},x)-\Phi_a(y_{-n},q_\alpha)]\\
&=u(q_\alpha)+b_{\alpha,q_\alpha}(x).
\end{aligned}
\]
Thus every term in \eqref{eq:criticalrepresentation} is an upper bound for $u(x)$.

For the reverse inequality, fix $x\in V$. Proposition~\ref{prop:calibrated} gives a backward $u$-calibrated path $(\cdots\to x_{-1}\to x_0=x)$. Let $\beta\in\B_a^-(u)$ be the class represented by this path. For the vertex $q_\beta$ already chosen for $\beta$, we have
\[
\begin{aligned}
u(q_\beta)-u(x_{-n})&\le\Phi_a(x_{-n},q_\beta),\\
u(x)-u(x_{-n})&=\Phi_a(x_{-n},x).
\end{aligned}
\]
Consequently,
\[
\begin{aligned}
u(x)&\ge u(q_\beta)+\lim_{n\to\infty}
[\Phi_a(x_{-n},x)-\Phi_a(x_{-n},q_\beta)]\\
&=u(q_\beta)+b_{\beta,q_\beta}(x)\\
&\ge\inf_{\alpha\in\B_a^-(u)}
\{u(q_\alpha)+b_{\alpha,q_\alpha}(x)\}.
\end{aligned}
\]
This proves the formula; the term indexed by $\beta$ attains the infimum at $x$.
\end{proof}
For each $\alpha\in\B_a^-(u)$, we use the same symbol $\alpha$ for its unique representative vanishing at the fixed base vertex $o$. The first inequality in the proof, with equality at $x=q_\alpha$, also gives
\begin{equation}\label{eq:lambda}
\lambda_u(\alpha):=\sup_{y\in V}\{u(y)-\alpha(y)\}
=\max_{y\in V}\{u(y)-\alpha(y)\}
=u(q_\alpha)-\alpha(q_\alpha)\in\R.
\end{equation}
Thus each function $u(q_\alpha)+b_{\alpha,q_\alpha}$ is independent of the selected path and vertex, and \eqref{eq:criticalrepresentation} can equivalently be written as
\[
u(x)=\min_{\alpha\in\B_a^-(u)}\{\lambda_u(\alpha)+\alpha(x)\}.
\]

\begin{corollary}\label{cor:AubryBusemannuniqueness}
Suppose $\A_c^V\ne\varnothing$. The following are equivalent:
\begin{enumerate}[label=\textup{(\roman*)}]
\item Any two critical DFE solutions that agree on $\A_c^V$ agree on $V$.
\item For every $\alpha\in\B_c^-$ and any representative $b$ of $\alpha$,
\[
b(x)=\inf_{z\in\A_c^V}\{b(z)+S_c(z,x)\},\qquad x\in V.
\]
\end{enumerate}
Equivalently, any two critical network viscosity solutions that agree on $\A_c^V$ agree on $\Gamma$.
\end{corollary}
\begin{proof}
By Theorem~\ref{thm:Aubrydata}, the right-hand side of \textup{(ii)} is a critical solution with the same Aubry data as $b$, so \textup{(i)} implies \textup{(ii)}.

Conversely, assume \textup{(ii)} and let $u=T_cu$. Using the representation above and interchanging the two infima, we obtain
\[
\begin{aligned}
\inf_{z\in\A_c^V}\{u(z)+S_c(z,x)\}
&=\inf_{\alpha\in\B_c^-(u)}
\left\{\lambda_u(\alpha)+\inf_{z\in\A_c^V}\{\alpha(z)+S_c(z,x)\}\right\}\\
&=\inf_{\alpha\in\B_c^-(u)}\{\lambda_u(\alpha)+\alpha(x)\}=u(x).
\end{aligned}
\]
The second line uses \textup{(ii)} for the representative vanishing at $o$. Thus the values of $u$ on $\A_c^V$ determine $u$ on $V$, proving \textup{(i)}. The network assertion follows from Theorem~\ref{thm:trace}.
\end{proof}

At every $a\ge c$, a nonempty family of DFE solutions $v_i$ and real constants $k_i$ gives another solution whenever $v=\inf_i(k_i+v_i)$ is finite on $V$. Indeed, the infimum over $i$ commutes with the minimum over incoming edges, so $T_av=\inf_i(k_i+T_av_i)=v$. Formula~\eqref{eq:criticalrepresentation} represents every solution in this way using elements of $\B_a^-(u)$. Other choices of coefficients can give the same pointwise infimum.

At $a=c$, Proposition~\ref{prop:Busemannsubset} gives $\B_c^-(u)\subseteq\B_c^-\subseteq\A_c^-$, and $\B_c^-$ contains the image of every static class. By Theorem~\ref{thm:extended}, the preceding construction of solutions by pointwise infima also applies to any nonempty family in $\A_c^-$ with real coefficients, provided its infimum after adding the coefficients is finite at each vertex.

At this level, Theorem~\ref{thm:criticalrepresentation} is the network counterpart of \cite[Theorems~0.5 and~5.7]{Contreras}. Its proof requires neither uniqueness of the selected calibrated paths nor the graph property used in the parametrization by strictly dominated data in \cite[Theorem~0.4]{Contreras}.

The discrete counterpart of the graph property used in \cite[Theorem~0.4]{Contreras} fails under the standing assumptions. In Example~\ref{ex:lattice}, every vertex $q$ lies in the interior of two $b$-calibrated paths with $b\equiv0$. Their backward rays ending at $q$ represent the same Busemann class $[0]$ and enter $q$ along different edges. Thus no choice of $q$ gives a unique incoming direction for this class. The graph property needed for Contreras's bijective parametrization by strictly dominated data is therefore unavailable here, and an analogous conclusion cannot be inferred from the preceding representation theorem without additional hypotheses. Theorem~\ref{thm:criticalrepresentation} remains valid because it requires only one suitable calibrated path for each $\alpha\in\B_c^-(u)$.

\section{Return from DFE to Hamilton--Jacobi}\label{sec:lifting}
Theorem~\ref{thm:trace} identifies network viscosity solutions with their DFE traces and gives uniqueness of the extension of a solution from $V$ to $\Gamma$. Corollary~\ref{thm:critical} identifies $[c,\infty)$ as the set of levels admitting network subsolutions, and Theorem~\ref{thm:existence} proves that a global network viscosity solution exists at every such level. We now use the extension formula to describe calibration, prescribed Aubry data, and Busemann representations on the whole network.

\subsection{The edgewise extension}
\begin{definition}\label{def:lift}
For $a\ge c$ and a discrete subsolution $u$, the function $\mathcal L_a u$ is specified on the geometric edge parametrized by $e:x\to y$ by
\begin{equation}\label{eq:lift}
(\mathcal L_a u)\circ\gamma_e(s)=
\min\left\{u(x)+\int_0^sp_{e,a}^+(t)\,dt,
\ u(y)-\int_s^1p_{e,a}^-(t)\,dt\right\}.
\end{equation}
\end{definition}
By Theorem~\ref{thm:trace}, $\mathcal L_a u$ is the unique network subsolution extending $u$ that solves \eqref{eq:HJ} on every open edge. It is a network viscosity solution exactly when $u=T_a u$. Thus restriction to $V$ and $\mathcal L_a$ are inverse bijections between network viscosity solutions and DFE solutions at level $a$.

\begin{proposition}[Maximality and stability of the extension]\label{thm:lift}
Fix $a\ge c$ and let $u,v$ be discrete $a$-subsolutions. Then $\mathcal L_a u$ is the greatest network $a$-subsolution with trace $u$. For every $K\in\R$,
\[
\mathcal L_a(u+K)=\mathcal L_a u+K,\qquad
u\le v\ \Longrightarrow\ \mathcal L_a u\le\mathcal L_a v.
\]
On every edge $e:x\to y$,
\begin{equation}\label{eq:liftstability}
\sup_{s\in[0,1]}|\mathcal L_a u(\gamma_e(s))-\mathcal L_a v(\gamma_e(s))|
\le\max\{|u(x)-v(x)|,|u(y)-v(y)|\}.
\end{equation}
Consequently, if discrete $a$-subsolutions $u_n$ converge pointwise to $u$ on $V$, then $\mathcal L_a u_n\to\mathcal L_a u$ locally uniformly on $\Gamma$.
\end{proposition}
\begin{proof}
Let $W$ be a network $a$-subsolution with trace $u$. On each edge, $W$ and $\mathcal L_a u$ have the same endpoint values, so Proposition~\ref{prop:local}(ii) gives $W\le\mathcal L_a u$ there.

Commutation with addition of constants and preservation of order follow directly from Definition~\ref{def:lift}. Estimate~\eqref{eq:liftstability} follows because, on each edge, the integrals in \eqref{eq:lift} are the same for $u$ and $v$. Every compact subset of $\Gamma$ meets only finitely many edges, so applying this estimate on those edges gives the asserted convergence.
\end{proof}

\begin{definition}[Calibrated paths on the network]\label{def:networkcalibration}
Let $a\ge c$ and let $U$ be a network $a$-subsolution. Consider the segment of an oriented arc $\gamma_e$ traversed from $\gamma_e(s_0)$ to $\gamma_e(s_1)$, where $0\le s_0<s_1\le1$. We call this segment \emph{$U$-calibrated} if the increment of $U$ on every part of the segment equals its directed action, that is, if
\[
U(\gamma_e(t))-U(\gamma_e(r))
=\int_r^t p_{e,a}^+(s)\,ds
\qquad (s_0\le r<t\le s_1).
\]
For the reverse traversal, use $\gamma_{\bar e}$ on $[1-s_1,1-s_0]$.

A finite or backward infinite path formed by concatenating such segments is \emph{$U$-calibrated} if each of its segments is $U$-calibrated. For a full edge $e$, this condition is equivalent to the endpoint equality $U(t(e))-U(o(e))=\sigma_a(e)$ of Definition~\ref{def:calibration}.
\end{definition}

\begin{proposition}\label{prop:networkcalibration}
Let $a\ge c$ and let $U$ be a network viscosity solution at level $a$. Every $\xi\in\Gamma$ is the endpoint of a backward infinite $U$-calibrated path.
\end{proposition}
\begin{proof}
Write $u=U|_V$. For a vertex $\xi$, Proposition~\ref{prop:calibrated} supplies a backward $u$-calibrated path ending there. On each of its oriented edges the endpoint increment equals $\int_0^1 p_{e,a}^+(s)\,ds$. Since $(U\circ\gamma_e)'\le p_{e,a}^+$ almost everywhere by Proposition~\ref{prop:local}(i), equality of the integrals gives equality of the derivatives almost everywhere on that edge.

Now let $\xi=\gamma_e(s)$ lie in an edge interior. Orient the edge so that the minimum in \eqref{eq:lift} at $\xi$ is attained from $o(e)$, reversing the edge and replacing $s$ by $1-s$ if necessary. Then $U(\xi)-U(o(e))=\int_0^s p_{e,a}^+(t)\,dt$. The same derivative bound gives calibration on $[0,s]$. Appending this segment to a backward calibrated path ending at $o(e)$ gives the required path. If both entries attain the minimum, either orientation works.
\end{proof}

\subsection{Aubry data and representation on the network}
Proposition~\ref{prop:continuousrigidity} shows that critical subsolutions have the same derivative in the interior of each Aubry edge, as Siconolfi and Sorrentino proved for finite networks in \cite[Theorem~7.5]{SS18}. Proposition~\ref{thm:networkAubrydata} gives the network counterparts of Theorem~\ref{thm:Aubrydata} on maximal extensions of Aubry data and Proposition~\ref{prop:recurrenceuniqueness} on uniqueness under the recurrence assumption. Proposition~\ref{prop:networkrepresentation} and Theorem~\ref{thm:criticalnetworkrepresentation} give the network versions of the Busemann representations in Proposition~\ref{thm:representation} and Theorem~\ref{thm:criticalrepresentation}, indexed by vertices and by Busemann classes, respectively.

\begin{proposition}\label{prop:continuousrigidity}
If $e\in\A_c^E$ and $U$ is any network critical subsolution, then
\begin{equation}\label{eq:rigidbranch}
U\circ\gamma_e(s)=U(o(e))+\int_0^sp_{e,c}^+(t)\,dt.
\end{equation}
In particular, its restriction is $C^1$ in the edge coordinate, and every critical subsolution has the same derivative there. If two critical subsolutions are given, their difference is constant on each static class.
\end{proposition}
\begin{proof}
Write $u=U|_V$. This trace calibrates $e$ by Proposition~\ref{thm:Aubry}, while the local subsolution bounds give $(U\circ\gamma_e)'\le p_{e,c}^+$ almost everywhere. Consequently
\[
\int_0^1\bigl[p_{e,c}^+(s)-(U\circ\gamma_e)'(s)\bigr]\,ds
=\sigma_c(e)-[U(t(e))-U(o(e))]=0.
\]
The nonnegative integrand must vanish almost everywhere. Absolute continuity gives \eqref{eq:rigidbranch}, and continuity of the root gives $C^1$ regularity.

For distinct vertices in the same static class, the two domination bounds agree:
\[
S_c(x,y)=-S_c(y,x)\le u(y)-u(x)\le S_c(x,y).
\]
Every critical trace therefore has the same increment between these vertices. Subtracting the increments for two traces proves constancy of their difference on each static class.
\end{proof}

\begin{remark}[Strict subsolutions on open edges]
The function $\mathcal L_cu_*$, with $u_*$ as in Proposition~\ref{thm:strictsubsolution}, solves the equation in each open edge; discrete strictness means strictness of an endpoint inequality. This does not make $\mathcal L_cu_*$ a strict viscosity subsolution in the edge interiors, and it is a global network solution only if $T_cu_*=u_*$. If both oriented inequalities on an edge are strict and $c>a_e$, one can instead choose a derivative strictly between $p_{e,c}^-$ and $p_{e,c}^+$ whose integral is the required increment. A constant convex combination of the two roots does this, and \eqref{eq:strictsublevel} gives a strict interior subsolution on that edge. This statement does not follow from just one strict oriented inequality, and it supplies no uniform strictness over all edges.
\end{remark}

\begin{proposition}\label{thm:networkAubrydata}
Suppose $\A_c^V\ne\varnothing$ and let $g:\A_c^V\to\R$ be admissible in the sense of Definition~\ref{def:Aubrydata}. Then
\begin{equation}\label{eq:networkAubrydata}
U_g(\xi)=\inf_{z\in\A_c^V}
\bigl\{g(z)+\bigl(\mathcal L_c S_c(z,\cdot)\bigr)(\xi)\bigr\},
\qquad \xi\in\Gamma,
\end{equation}
is a critical network viscosity solution extending $g$ and is the greatest critical network subsolution with those data. If $U$ is a critical network viscosity solution with the same data and every vertex is the endpoint of a backward $U|_V$-calibrated path meeting $\A_c^V$, then $U=U_g$ on $\Gamma$.
\end{proposition}
\begin{proof}
Let $u_g$ be the maximal discrete extension from Theorem~\ref{thm:Aubrydata}. For $z\in\A_c^V$, $S_c(z,\cdot)$ is a critical solution by Proposition~\ref{thm:Aubry}. In \eqref{eq:lift}, the minimum of the two endpoint terms commutes with the infimum over $z$. Applying $\mathcal L_c$ to \eqref{eq:Aubryextension} therefore gives \eqref{eq:networkAubrydata}, with $U_g=\mathcal L_c u_g$ a critical solution by Theorem~\ref{thm:trace}.

If $W$ is a critical network subsolution extending $g$, its trace $w=W|_V$ satisfies $w\le u_g$. Proposition~\ref{thm:lift} gives $W\le\mathcal L_c w\le\mathcal L_c u_g=U_g$. Under the stated recurrence assumption, Proposition~\ref{prop:recurrenceuniqueness} gives $U|_V=u_g$, so Theorem~\ref{thm:trace} yields $U=U_g$.
\end{proof}
Example~\ref{ex:Aubrydata} gives two distinct critical DFE solutions with the same data on a nonempty Aubry set. Their network extensions remain distinct since they differ at a vertex.

\begin{proposition}[Representation formula I]\label{prop:networkrepresentation}
Let $a\ge c$, let $U$ be a network viscosity solution at level $a$, and put $u=U|_V$. For each $x\in V$, choose a backward $u$-calibrated path ending at $x$ and let $b_x$ be its Busemann function vanishing at $x$. Then
\begin{equation}\label{eq:networkrepresentation}
U(\xi)=\min_{x\in V}\bigl\{u(x)+(\mathcal L_a b_x)(\xi)\bigr\},
\qquad \xi\in\Gamma.
\end{equation}
\end{proposition}
\begin{proof}
Proposition~\ref{thm:representation} gives the asserted minimum on $V$. To see why attainment extends to $\Gamma$, suppose more generally that $u=\min_i v_i$ on $V$ for a family of discrete $a$-solutions. By Proposition~\ref{thm:lift}, $\mathcal L_a v_i\ge U$ for every $i$. At an interior point $\xi$, choose an endpoint $z$ whose term in \eqref{eq:lift} attains $U(\xi)$, and an index $i$ with $v_i(z)=u(z)$. The term from $z$ has the same value for both lifts, so $(\mathcal L_a v_i)(\xi)\le U(\xi)$. Thus $(\mathcal L_a v_i)(\xi)=U(\xi)$. Taking $v_x=u(x)+b_x$ gives \eqref{eq:networkrepresentation}.
\end{proof}

\begin{theorem}[Representation formula II]\label{thm:criticalnetworkrepresentation}
Let $a\ge c$, let $U$ be a network viscosity solution at level $a$, and put $u=U|_V$. Represent each $\alpha\in\B_a^-(u)$ by the function vanishing at $o$, and let $\lambda_u(\alpha)$ be given by \eqref{eq:lambda}. For every $\xi\in\Gamma$ and any choice of terminal vertices $q_\alpha$ as in Definition~\ref{def:Busemannsolution},
\begin{equation}\label{eq:criticalnetworkrepresentation}
\begin{aligned}
U(\xi)
&=\min_{\alpha\in\B_a^-(u)}
\bigl\{U(q_\alpha)+(\mathcal L_a b_{\alpha,q_\alpha})(\xi)\bigr\}\\
&=\min_{\alpha\in\B_a^-(u)}
\bigl\{\lambda_u(\alpha)+(\mathcal L_a\alpha)(\xi)\bigr\}.
\end{aligned}
\end{equation}
Here $\mathcal L_a b_{\alpha,q_\alpha}$ is a network viscosity solution at level $a$ vanishing at $q_\alpha$. Each summand lies above $U$ on $\Gamma$ and is independent of the chosen path and terminal vertex representing $\alpha$.
\end{theorem}
\begin{proof}
Theorem~\ref{thm:criticalrepresentation} gives the first minimum on $V$. The argument of Proposition~\ref{prop:networkrepresentation} extends it to every $\xi\in\Gamma$, with attainment. Each term dominates $U$, and Theorem~\ref{thm:trace} lifts $b_{\alpha,q_\alpha}$ to a network solution vanishing at $q_\alpha$. By \eqref{eq:lambda} and Proposition~\ref{thm:lift}, $U(q_\alpha)+\mathcal L_a b_{\alpha,q_\alpha}=\lambda_u(\alpha)+\mathcal L_a\alpha$, giving the second minimum and independence of the choices.
\end{proof}
At the critical level, Proposition~\ref{prop:Busemannsubset} gives $\B_c^-(u)\subseteq\A_c^-$. Thus the classes indexing \eqref{eq:criticalnetworkrepresentation} at $a=c$ are extended static classes.

\section{Examples}\label{sec:examples}
All examples use unit edges and position-independent quadratic Hamiltonians. Consequently (HJ1)--(HJ3) and \textup{(\ref{ass:threshold})} hold, with reverse Hamiltonians always defined by \eqref{eq:orientation}. The coefficients in each example are uniformly bounded, which gives uniform coercivity, and the stated values of $H_e(0)$ verify the bound in \textup{(\ref{ass:zero-momentum})}.

\subsection{Return actions and the discrete functional equation}

Proposition~\ref{prop:Uz} gives $T_aU_z=U_z$ on $V\setminus\{z\}$. Example~\ref{ex:chain} shows that this equality can fail there for $S_a(z,\cdot)$, although the two potentials differ only at $z$. At the critical level, Proposition~\ref{thm:Aubry} characterizes Aubry vertices by the equality in
\[
\{z\in V:T_cU_z=U_z\}=\A_c^V
\subseteq\{z\in V:T_c(S_c(z,\cdot))=S_c(z,\cdot)\}.
\]
The inclusion follows from $U_z=S_c(z,\cdot)$ at every Aubry source $z$. Example~\ref{ex:Fz} shows that it can be strict.

\begin{example}\label{ex:chain}
On $\Z$, take $H_e(p)=p^2$ on each edge between consecutive integers. Then $a_0=c=M_0=0$. Fix $a>0$ and put $r=\sqrt a$. Each step costs $r$. A monotone path minimizes the action between distinct vertices, and a single backtrack minimizes the return action. Thus
\begin{equation}\label{eq:chainactions}
S_a(m,n)=r|n-m|\quad(m\ne n),\qquad S_a(n,n)=2r.
\end{equation}
In particular, $S_a(0,1)=r$, whereas $T_a(S_a(0,\cdot))(1)=3r$: both predecessors of $1$ have potential $2r$ (Figure~\ref{fig:chain-potentials}). Changing the diagonal value to zero gives $U_0(n)=r|n|$, which solves the DFE at every $n\ne0$ and satisfies $T_aU_0(0)=2r$.
\begin{center}
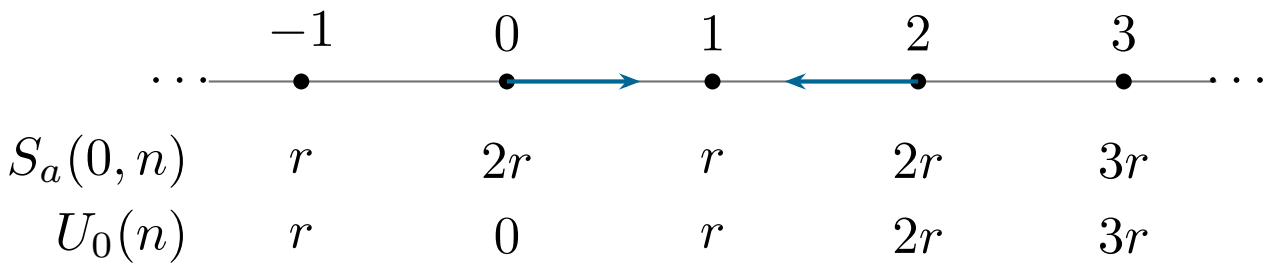

\begin{minipage}{.86\linewidth}
\centering
\begin{tikzpicture}[x=1.36cm,y=.62cm,font=\small,>=Stealth]
  \draw[black!55] (-1.45,0) -- (3.45,0);
  \foreach \x in {-1,0,1,2,3}{
    \fill (\x,0) circle[radius=1.5pt];
    \node[above=2pt] at (\x,0) {$\x$};
  }
  \foreach \x in {-1.57,3.57} \node at (\x,0) {$\cdots$};
  \foreach \a/\b in {0/1,2/1}{
    \draw[MidnightBlue,thick,-{Stealth[length=4pt]}] (\a,0) -- ({.35*\a+.65*\b},0);
  }
  \node[anchor=east] at (-1.45,-.85) {$S_a(0,n)$};
  \node[anchor=east] at (-1.45,-1.65) {$U_0(n)$};
  \foreach \x/\raw/\adjusted in {-1/r/r,0/2r/0,1/r/r,2/2r/2r,3/3r/3r}{
    \node at (\x,-.85) {$\raw$};
    \node at (\x,-1.65) {$\adjusted$};
  }
\end{tikzpicture}
\captionsetup{font=small}
\captionof{figure}{Potentials on the integer chain in Example~\ref{ex:chain}.
At vertex $1$, each incoming step costs $r$. The minimum is $3r$ for $S_a(0,\cdot)$ and $r$ for $U_0$.}
\label{fig:chain-potentials}
\end{minipage}
\end{center}

\end{example}

\begin{example}\label{ex:Fz}
On the half-line $\{0,1,\ldots\}$, take $H_{0\to1}(p)=p^2+p$, its reverse $H_{1\to0}(p)=p^2-p$, and $H(p)=p^2$ on the remaining edges. Then $a_0=c=M_0=0$. Only the step $1\to0$ has positive critical action, equal to one. Hence
\[
S_c(0,0)=1,\qquad S_c(0,n)=0\quad(n\ge1),\qquad U_0\equiv0.
\]
For every $n\ge1$, the backtrack $n\to n+1\to n$ has zero action, so $S_c(n,n)=0$. Since $S_c(0,0)=1$, the Aubry set is $\A_c^V=\{1,2,\ldots\}$. Nevertheless, $S_c(0,\cdot)$ solves the DFE everywhere: at $0$ its Bellman value is $0+1$, and each $n\ge1$ has a zero-cost incoming edge from $n+1$. In contrast, $T_cU_0(0)=1>U_0(0)$.
\end{example}

\subsection{\texorpdfstring{$\A_c^0\subsetneq\A_c^V=\A_c^P$}{A_c^0 strictly contained in A_c^V = A_c^P}}

Every vertex can belong to the Aubry set even though no closed walk has zero action.

\begin{example}\label{ex:ladder}
Take two chains $(v_n)_{n\ge0}$ and $(w_n)_{n\ge0}$ with $v_0=w_0=q$, and join $v_n$ to $w_n$ for each $n\ge1$. At level zero prescribe
\[
\sigma_0(v_{n-1}\to v_n)=\sigma_0(w_n\to w_{n-1})=0,
\qquad \sigma_0(v_n\to w_n)=2^{-n}.
\]
Each reverse edge costs one. As shown in Figure~\ref{fig:ladder}, the walk from $q$ along the $v$-chain, across the $n$th bridge and back along the $w$-chain costs $2^{-n}$.

To realize these actions, for an edge with prescribed cost $p$ and reverse cost $q'$ take
\begin{equation}\label{eq:quadraticrealization}
H_e(P)=\left(P-\frac{p-q'}2\right)^2-\left(\frac{p+q'}2\right)^2.
\end{equation}
The roots at zero are $p$ and $-q'$, and $H_{\bar e}(P)=H_e(-P)$. The local thresholds are $-1/4$ on the chains and $-(1+2^{-n})^2/4$ on the bridges, so $a_0=-1/4$.

Fix $a\in[a_0,0)$ and let $C_n$ be the closed walk crossing the $n$th bridge in Figure~\ref{fig:ladder}. Its $n$ outward steps on the $v$-chain and $n$ return steps on the $w$-chain all have $(p,q')=(0,1)$, so each has action $\sqrt{a+1/4}-1/2<0$. The bridge action is increasing in the energy, hence $\sigma_a(v_n\to w_n)\le\sigma_0(v_n\to w_n)=2^{-n}$. Therefore
\[
\sigma_a(C_n)\le 2n\bigl(\sqrt{a+1/4}-1/2\bigr)+2^{-n}.
\]
For this fixed $a$, the right-hand side tends to $-\infty$ as $n\to\infty$, so some $C_n$ has negative action. Proposition~\ref{thm:negativecycle} thus excludes every level in $[a_0,0)$. At level zero every edge has nonnegative action, so the same criterion gives $c=0$.

The zero-cost edges form no closed walk. Yet every fixed vertex lies on the return walks above for all sufficiently large $n$, and their actions tend to zero. Thus
\[
\A_c^0=\varnothing,\qquad \A_c^V=\A_c^P=V.
\]
\begin{center}
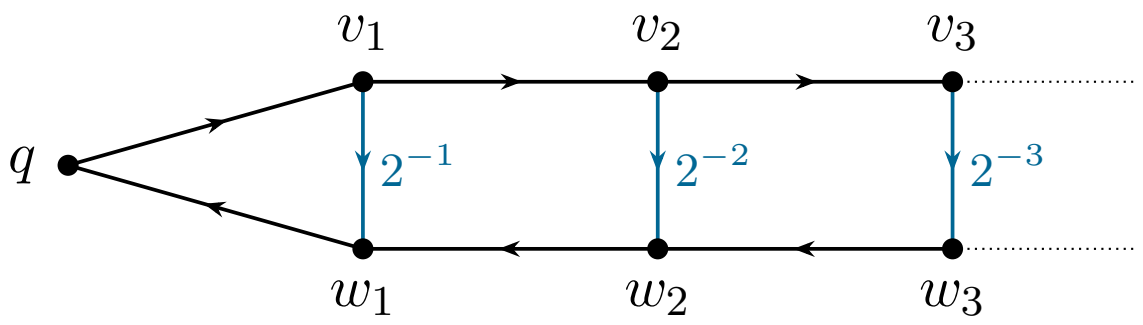

\begin{minipage}{0.85\linewidth}
\centering
\begin{tikzpicture}[x=1.95cm,y=0.85cm,>=Stealth,
  vertex/.style={circle,fill,inner sep=1.4pt},
  directed/.style={line width=.7pt,postaction={decorate},
    decoration={markings,mark=at position .54 with {\arrow{Stealth[length=4pt]}}}},
  cost/.style={font=\footnotesize,fill=white,inner sep=1pt}]
  \coordinate (q) at (0,0);
  \foreach \k in {1,2,3}{
    \coordinate (v\k) at (\k,.65);
    \coordinate (w\k) at (\k,-.65);
  }
  \draw[directed] (q) -- (v1);
  \draw[directed] (w1) -- (q);
  \foreach \a/\b in {1/2,2/3}{
    \draw[directed] (v\a) -- (v\b);
    \draw[directed] (w\b) -- (w\a);
  }
  \foreach \k in {1,2,3}{
    \draw[directed,MidnightBlue] (v\k) -- (w\k);
    \node[cost,right=2pt,text=MidnightBlue] at (\k,0) {$2^{-\k}$};
    \node[vertex,label=above:$v_{\k}$] at (v\k) {};
    \node[vertex,label=below:$w_{\k}$] at (w\k) {};
  }
  \node[vertex,label=left:$q$] at (q) {};
  \foreach \y in {-.65,.65} \draw[densely dotted] (3,\y) -- (3.62,\y);
\end{tikzpicture}
\captionsetup{font=small}
\captionof{figure}{Critical actions in Example~\ref{ex:ladder}. Following the upper chain from $q$, crossing the $n$th bridge, and returning along the lower chain costs $0+2^{-n}+0$. Each reverse edge costs one.}
\label{fig:ladder}
\end{minipage}
\end{center}

\end{example}

\subsection{Aubry data need not determine a critical solution}

In Example~\ref{ex:empty}, the Aubry set is empty and the Peierls barrier is infinite on the diagonal, yet there are two distinct critical solutions. Example~\ref{ex:Aubrydata} illustrates the role of recurrence in Proposition~\ref{prop:recurrenceuniqueness}: two critical solutions agree on a nonempty Aubry set, but only one satisfies the recurrence assumption and equals the maximal extension of their common trace.

\begin{example}\label{ex:empty}
On $\Z$, set $r_n=(|n|+2)^{-1}$ and give the edge between $n$ and $n+1$ the Hamiltonian $H_n(p)=p^2+1-r_n^2$ in both orientations. The local thresholds $1-r_n^2$ tend to $1$ without attaining it, so $a_0=c=M_0=1$. At $c$ each crossing of this edge costs $r_n$. The cheapest return from $n$ is an immediate backtrack, giving
\[
S_c(n,n)=2\min\{r_{n-1},r_n\}>0,\qquad \A_c^0=\A_c^V=\A_c^P=\varnothing.
\]
Define $L(0)=0$ and $L(n+1)-L(n)=r_n$. Then $L$ and $-L$ both solve the DFE at the critical level: at $n$ the minimum is attained from $n-1$ for $L$ and from $n+1$ for $-L$.

Moreover, $h_c(n,n)=+\infty$ for every $n$. Since $L(n)\to\pm\infty$ as $n\to\pm\infty$, a return walk from $n$ with bounded action stays in a fixed finite interval of vertices: reaching $m$ already costs at least $|L(m)-L(n)|$. The least edge cost there is positive, so the number of steps is bounded as well.
\end{example}

\begin{example}\label{ex:Aubrydata}
On the half-line $\{0,1,\ldots\}$, take $H(p)=p^2$ on the chain and attach at $0$ a loop with $H(p)=p^2+1$ in both orientations. The loop gives $a_0=c=M_0=1$. At $c$ a chain step costs one and the loop costs zero, so $\A_c^V=\{0\}$.

The datum $g(0)=0$ admits the two critical solutions $u(n)=n$ and $v(n)=-n$. At $n\ge1$ the Bellman minimum is attained from $n-1$ for $u$ and from $n+1$ for $v$; at $0$ the loop gives equality for both. From each $n\ge1$, the backward $u$-calibrated path through $n-1,\ldots,0$ reaches the Aubry set. Thus Proposition~\ref{prop:recurrenceuniqueness} gives $u=u_g$, with $u_g(n)=g(0)+S_c(0,n)=n$. Every backward $v$-calibrated path from $n\ge1$ instead follows $n+1,n+2,\ldots$ and misses $0$ (Figure~\ref{fig:halfline-recurrence}). Hence $v$ fails the recurrence assumption and $v(n)=-n<u_g(n)$ for $n\ge1$.
\begin{center}
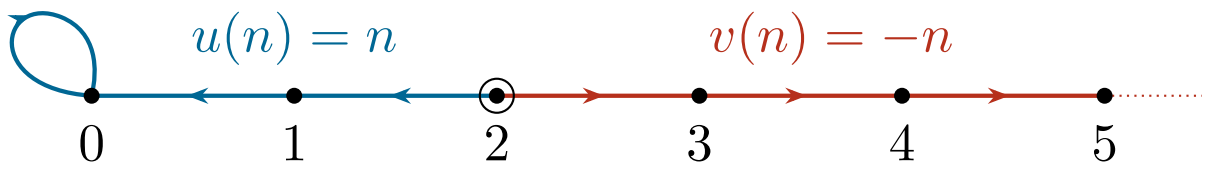

\begin{minipage}{.86\linewidth}
\centering
\begin{tikzpicture}[x=1.34cm,y=1cm,font=\small,
  backward/.style={thick,postaction={decorate},
    decoration={markings,mark=at position .53 with {\arrow{Stealth[length=4pt]}}}}]
  \draw[backward,MidnightBlue] (0,0) .. controls (-.55,.05) and (-.45,.68) .. (-.15,.52)
    .. controls (.03,.42) and (.03,.17) .. (0,0);
  \foreach \a/\b in {2/1,1/0} \draw[backward,MidnightBlue] (\a,0) -- (\b,0);
  \foreach \a/\b in {2/3,3/4,4/5} \draw[backward,BrickRed] (\a,0) -- (\b,0);
  \draw[densely dotted,BrickRed] (5,0) -- (5.48,0);
  \foreach \x in {0,...,5}{
    \fill (\x,0) circle[radius=1.5pt];
    \node[below=2pt] at (\x,0) {$\x$};
  }
  \draw (2,0) circle[radius=3.2pt];
  \node[text=MidnightBlue] at (1,.38) {$u(n)=n$};
  \node[text=BrickRed] at (3.65,.38) {$v(n)=-n$};
\end{tikzpicture}
\captionsetup{font=small}
\captionof{figure}{Calibrated paths in Example~\ref{ex:Aubrydata}. Arrows trace the paths backward from vertex $2$: the path for $u$ reaches $0$ and repeats the loop, while the path for $v$ escapes to infinity.}
\label{fig:halfline-recurrence}
\end{minipage}
\end{center}

\end{example}

\subsection{Failure of the graph property on the lattice}
\begin{example}\label{ex:lattice}
On $\Z^2$, assign $H_e(p)=p^2+p$ to every eastward and northward edge and $H_{\bar e}(p)=p^2-p$ to its reverse. Attach at $o=(0,0)$ a loop with Hamiltonian $p^2$ in both orientations. All lattice edge minima are $-1/4$, while the loop has local and periodic threshold zero. Therefore $a_0=0$. Moreover $M_0=0$, so $c=0$. The upper and lower roots of $p^2+p=0$ are $0$ and $-1$. Thus east and north actions are zero, west and south actions are one, and both loop actions are zero. Orientation compatibility and all uniform bounds hold.

For distinct vertices $z=(z_1,z_2)$ and $x=(x_1,x_2)$,
\begin{equation}\label{eq:latticepotential}
S_c(z,x)=(z_1-x_1)_++(z_2-x_2)_+.
\end{equation}
The lower bound counts the necessary net westward and southward displacement; a coordinatewise monotone path attains it. A closed lattice walk away from zero has positive integer action, and an immediate backtrack has action one. A walk using the loop from another vertex has to reach zero and return, at cost at least one. Hence
\[
S_c(o,o)=0,\qquad S_c(x,x)=1\ (x\ne o),\qquad
\A_c^V=\A_c^0=\{o\}.
\]
The function $d_c$ is
\[
d_c(z,x)=|z_1-x_1|+|z_2-x_2|,
\]
so all classes in $V/d_c$ are singletons and there is just one static class.

Fix any vertex $q=(i,j)$ and put $d_k=(i-k,j-k)$ for $k\ge0$, so $d_0=q$.
As shown in Figure~\ref{fig:lattice-staircases}, construct two backward rays by joining $d_{k+1}$ to $d_k$ for every $k\ge0$.
On each such square the first ray (blue) takes one step north and then one step east,
while the second (red) takes one step east and then one step north.
Thus the first ray enters $q$ from $(i-1,j)$ and the second from $(i,j-1)$.

Every step toward $q$ has zero action, so both rays are calibrated by $b\equiv0$.
Along either ray, let $z_n$ be the vertex $n$ steps before $q$, so that $z_{2k}=d_k$ for every $k\ge0$.
Both coordinates of $z_n$ tend to $-\infty$. For each fixed $x\in V$,
\eqref{eq:latticepotential} therefore gives $\Phi_c(z_n,x)=\Phi_c(z_n,o)=0$
for all sufficiently large $n$. Hence both normalized Busemann limits equal $b$.
This is an added boundary point, since every finite vertex image
\[
f_z^-(x)=(z_1-x_1)_++(z_2-x_2)_+-(z_1)_+-(z_2)_+
\]
is nonconstant. Both rays can be continued eastward past $q$ with zero action.
Thus even at an interior vertex of a calibrated path, the Busemann class $[0]$
and the vertex together do not determine the incoming edge.

\begin{center}
\begin{minipage}{0.96\linewidth}
\centering
\begin{tikzpicture}[
  x=1.36cm, y=1.36cm,
  lattice/.style={draw=black!32, line width=0.48pt},
  incoming/.style={line width=1.55pt, postaction={decorate},
    decoration={markings, mark=at position 0.58 with {\arrow{Stealth[length=4pt,width=4pt]}}}},
  tag/.style={font=\small, fill=white, inner sep=1.3pt}
]
  \foreach \x in {-2,...,5} \draw[lattice] (\x,-4.27) -- (\x,3.27);
  \foreach \y in {-4,...,3} \draw[lattice] (-2.27,\y) -- (5.27,\y);
  \foreach \x in {-2,...,5}
    \foreach \y in {-4,...,3} \fill[black!55] (\x,\y) circle[radius=1.25pt];

  \begin{scope}
    \clip (-2.27,-4.27) rectangle (5.27,3.27);
    \foreach \k in {0,...,6}{
      \coordinate (upper) at ({4-\k},{2-\k});
      \coordinate (lower) at ({3-\k},{1-\k});
      \draw[MidnightBlue,incoming] (lower) -- (lower |- upper);
      \draw[MidnightBlue,incoming] (lower |- upper) -- (upper);
      \draw[BrickRed,densely dashed,incoming] (lower) -- (lower -| upper);
      \draw[BrickRed,densely dashed,incoming] (lower -| upper) -- (upper);
    }
  \end{scope}
  \foreach \k in {0,...,6}
    \fill ({4-\k},{2-\k}) circle[radius=2pt];
  \foreach \k in {1,...,5}
    \node[tag,below right=2pt] at ({4-\k},{2-\k}) {$d_{\k}$};
  \node[tag,above right=3pt] at (4,2) {$q=d_0$};
  \node[tag,above left=2pt] at (3,2) {$(i-1,j)$};
  \node[tag,below right=2pt] at (4,1) {$(i,j-1)$};

  \draw[line width=0.95pt] (0,0)
    .. controls (-0.10,0.47) and (-0.55,0.54) .. (-0.51,0.22)
    .. controls (-0.48,0.02) and (-0.23,0.02) .. (0,0);
  \fill (0,0) circle[radius=2pt];
  \node[tag,above right=2pt] at (0,0) {$o=(0,0)$};
\end{tikzpicture}
\captionsetup{font=small}

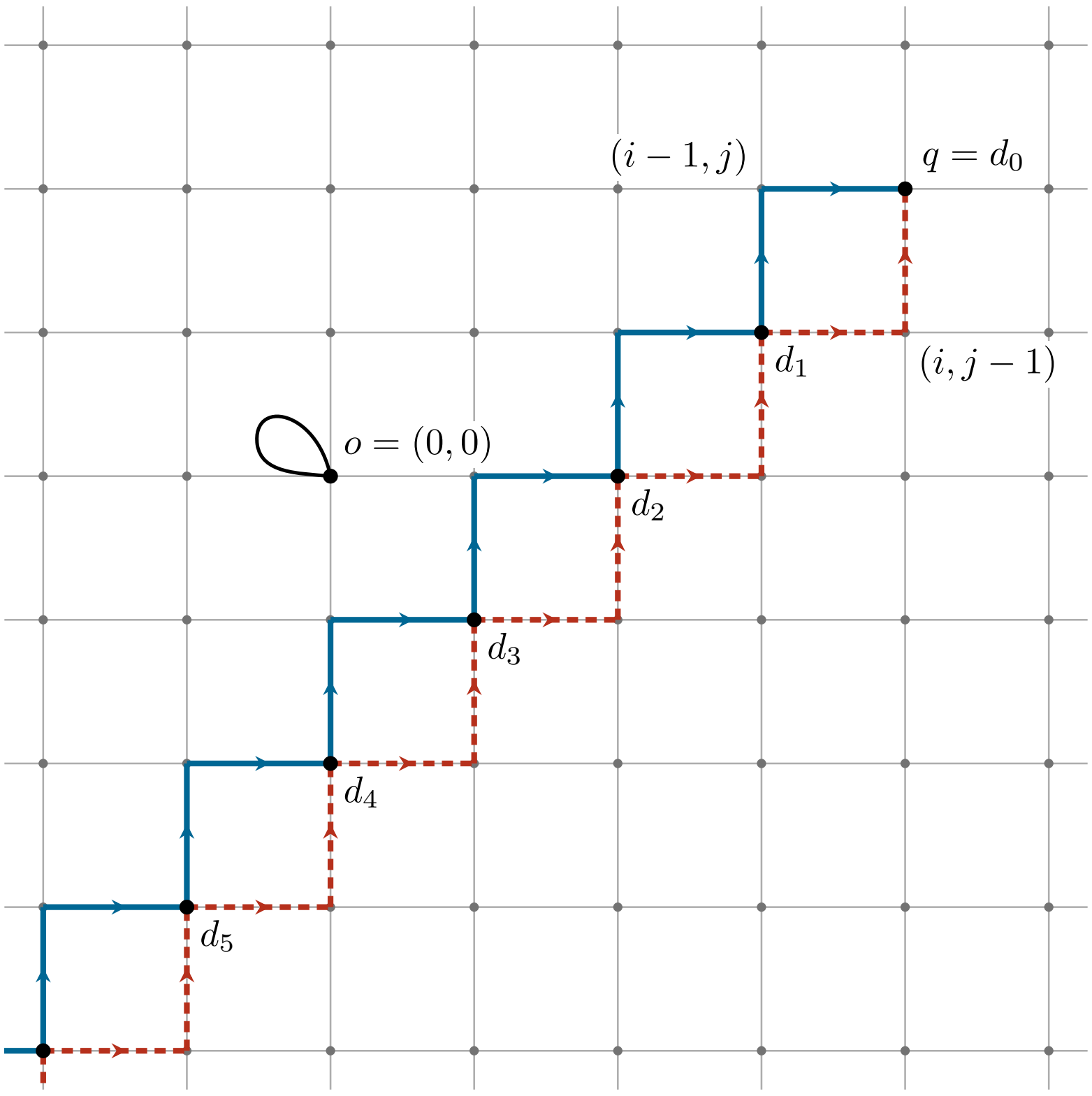
\captionof{figure}{The lattice network of Example~\ref{ex:lattice}, with its loop at
$o$ and the two backward rays ending at $q=(i,j)$, drawn here for $(i,j)=(4,2)$.
From $d_{k+1}$ to $d_k$, the solid blue ray travels north then east, and the
dashed red ray travels east then north. Arrows point toward $q$.}
\label{fig:lattice-staircases}
\end{minipage}
\end{center}

\end{example}
\section*{AI use statement}
ChatGPT was used to assist with literature searches, revision and language polishing, calculations, the construction of examples, figure preparation, and checks of the manuscript. All mathematical content was developed under the author's direction and was not generated independently by AI. The author takes full responsibility for all mathematical content and for the accuracy and integrity of the manuscript.

\section*{Acknowledgements}
The author is grateful to Professor Alfonso Sorrentino for helpful discussions and suggestions, for carefully reading the manuscript, and for his comments on its revision. The author also thanks Nanjing University for its institutional support.

\end{document}